\documentclass[11pt]{article}
\usepackage[margin=1in]{geometry}
\usepackage{amsmath,amssymb,amsthm}
\usepackage{graphicx}
\usepackage{booktabs}
\usepackage[hidelinks]{hyperref}
\usepackage{xcolor}
\usepackage{microtype}

\newtheorem{theorem}{Theorem}[section]
\newtheorem{proposition}[theorem]{Proposition}
\newtheorem{lemma}[theorem]{Lemma}
\newtheorem{corollary}[theorem]{Corollary}
\newtheorem{conjecture}[theorem]{Conjecture}
\theoremstyle{definition}
\newtheorem{definition}[theorem]{Definition}
\newtheorem{remark}[theorem]{Remark}

\newcommand{\R}{\mathbb{R}}
\newcommand{\clip}{\operatorname{clip}}
\newcommand{\avg}[1]{\langle #1\rangle}
\graphicspath{{figures/}}

\title{Strange Love\\[4pt]
\large Suspension Flows, Rank-One Attractors, and the Mathematics of Dating}
\author{Shantia Yarahmadian\\[2pt]
\small Department of Mathematics and Statistics, Mississippi State University}
\date{}

\begin{document}
\maketitle

\begin{abstract}
When feelings determine the time to the next date, an encounter changes both the emotional state and the time available for forgetting. We model this feedback by suspending a discrete encounter map under a state-dependent waiting time. We derive a formula for time-averaged feelings, identify a threshold for the effect of absence and describe the boundary between attraction and hostility for cooperative couples. We illustrate the framework with archetypes drawn from Western and Eastern love stories, from Romeo and Juliet and Layla and Majnun to the Cowherd and the Weaver Girl and arranged marriage. Numerical experiments suggest chaos under joint scheduling and in a two-calendar model with jealousy, modelled on Nizami's triangle of Khosrow, Shirin and Farhad. Our main theorem concerns a separate family in which Juliet sets the schedule and retains a small fraction of her pre-encounter feeling. We reduce the map to rank-one form and verify the critical orbit and transversality bounds by interval arithmetic. For each sufficiently small positive retention, a positive-measure set of scheduling sensitivities yields a strange attractor with a physical SRB measure. The proof allows sufficiently slow fading by Juliet between encounters.
\end{abstract}

\begin{flushright}
\emph{The course of true love never did run smooth.}\\[2pt]
{\small --- Shakespeare, \emph{A Midsummer Night's Dream}, Act~I, Scene~1}
\end{flushright}

\section{Introduction}

In 1988 Strogatz proposed that the affection of Romeo for Juliet, $R(t)$, and of Juliet for Romeo, $J(t)$, obey a linear system \cite{strogatz1988,strogatzbook}, now a staple of differential equations courses. Rinaldi and coauthors added nonlinear reactions, appeal and insecurity, and reconstructed Petrarch's cyclic love for Laura \cite{rinaldi1998,rinaldibook}; Sprott showed that love triangles can be chaotic \cite{sprott2004}; Gottman, Murray and collaborators fitted difference-equation models of marital interaction \cite{gottman2002}; and time delays, fractional derivatives and periodic or stochastic forcing have produced Hopf bifurcations, memory, stabilization and chaos \cite{liaoran2007,bielczyk2012,ahmad2007,wauer2007,barleycherif2011}. In all of these the lovers interact continuously or at equally spaced times. The closest recent models are those of Liu \cite{liu2026}, in which events in a marriage arrive as Poisson processes with constant, state-independent rates, and Guo et al.\ \cite{guo2025}, in which the interval between communications is a fixed delay. In none of these models does the state of the couple determine when they next meet. To our knowledge no love model lets the times at which the lovers meet depend on how they feel.

Yet feelings change most when two people are together, fade or idealize when they are apart, and the length of the separation is itself a consequence of the feelings: people who like each other meet sooner, people who quarrel stay away, and a quarrel may change the next encounter simply by delaying it. The natural object for such dynamics is a suspension \cite{cfs1982}: a map acting at discrete encounters and a roof function giving the time to the next one. By the Ambrose--Kakutani theorem every measurable flow without fixed points has this form \cite{ambrosekakutani1942}, so little is lost in generality. Equivalently, the model is an impulsive system with state-dependent impulse times, or a hybrid system with a clock reset at each encounter \cite{lakshmikantham1989,bainovsimeonov1993,goebel2012}, as for integrate-and-fire neurons \cite{keener1981,coombesbressloff1999} and pulse-coupled oscillators \cite{mirollostrogatz1990}. The framework is standard; its use for love dynamics, and the questions it raises there, are new.

Sections~\ref{sec:stories}--\ref{sec:theorems} introduce the examples and apply classical suspension formulas. Sections~\ref{sec:archetypes}--\ref{sec:cross} compare four schedules, give numerical evidence of chaos under joint scheduling, and examine cooperative dynamics, separation and competing calendars. Section~\ref{sec:rankone} contains the main existence proof. Sections~\ref{sec:thermo} and~\ref{sec:optimal} ask how scheduling changes entropy and welfare per unit time.

The technical question is whether a schedule can create the fold needed for a strange attractor. We answer it for a family with one decision maker and strong loss of memory at encounters. The original joint schedule presents a separate open problem (Conjecture~\ref{conj:rj}).

The tools are classical: suspensions, the formulas of Abramov and Kac, impulsive systems, monotone maps and Perron--Frobenius theory, thermodynamic formalism, impulse control and rank-one theory. The Date Night, Conservation of Drama, Average Happiness, Majnun, Magpie Bridge, Secret Date Night and Mother-in-Law theorems, the absence threshold and the variational principle of drama are short consequences of them; their interpretation is new, not their proofs. The new contributions are of three kinds. The first is the model itself, which turns questions about schedules, separation and memory into questions about roofs, fading and invariant measures. The second consists of results without antecedent in the love-dynamics literature: families as a monotone parameter, with the no-overtaking, Montague--Capulet and matchmaker results; convergence of every cooperative couple and the resulting trichotomy of love, hostility and the friend zone; the two-calendar triangle; and the robust numerical finding that feeling-driven schedules and jealousy each turn regular dynamics into chaos. The third, and the main technical contribution, is a normal form that places a dating map with state-dependent impulse times within rank-one theory, together with a computer-assisted verification that yields strange attractors with SRB measures, including when Juliet's feeling fades slowly between encounters (Section~\ref{sec:rankone}).

The archetypes are stylized readings of specific stories, not claims about how people in any culture love, and ``Eastern'' covers many traditions, which is why we name stories rather than regions. The humor is confined to names and interpretations; the definitions and proofs are meant to be read with a straight face.

\section{Dramatis personae}\label{sec:stories}

We recall the stories briefly, in the versions we use.

\emph{Romeo and Juliet.} In Shakespeare's tragedy \cite{shakespeare}, Romeo Montague and Juliet Capulet, of two feuding houses of Verona, fall in love at a feast and marry in secret. Romeo kills Juliet's cousin Tybalt and is banished; to escape a marriage arranged by her parents, Juliet takes a potion that makes her appear dead. The message explaining the plan never reaches Romeo, who poisons himself in her tomb, and Juliet, waking, takes her own life. It is the European model of a love chosen by the lovers, in secret meetings that they arrange, against their families.

\emph{Layla and Majnun.} Going back to Arabic accounts of the seventh-century poet Qays ibn al-Mulawwah, the story was given its classic Persian form by Nizami Ganjavi in 1188 \cite{nizami}. Qays and Layla fall in love as children; his love becomes so public that her father refuses the marriage and Layla is married to another. Qays withdraws into the desert, composes poetry to her and is called \emph{majnun}, ``possessed''. They meet only rarely, and he dies at her grave. In the Sufi reading separation is the substance of love rather than an obstacle to it.

\emph{The Cowherd and the Weaver Girl.} In the Chinese legend \cite{qixi}, a celestial weaver marries a mortal cowherd. The heavens separate them by the Silver River, the Milky Way, and allow them to meet once a year, on the seventh day of the seventh lunar month, when magpies form a bridge; the day is celebrated as Qixi in China and Tanabata in Japan.

\emph{Khosrow, Shirin and Farhad.} In Nizami's \emph{Khosrow and Shirin} \cite{nizamikhosrow}, the Armenian princess Shirin and the Sasanian king Khosrow pursue each other through years of near meetings, while Khosrow marries others. The sculptor Farhad falls hopelessly in love with Shirin; the jealous Khosrow sets him to cut through Mount Bisotun and, when he nearly succeeds, sends him false news of Shirin's death, and Farhad throws himself from the mountain. Khosrow and Shirin eventually marry.

\emph{Love after marriage.} In arranged marriage, historically widespread and still common in South Asia and elsewhere, families choose the spouses and the expectation is ``first marriage, then love'': near strangers live together from the start and grow into affection.

\emph{Two Western counterparts.} In the \emph{Vita Nuova} \cite{dante}, Dante sees Beatrice when both are nine and receives her greeting nine years later; his lifelong devotion was to a woman he scarcely met. In the \emph{Odyssey} \cite{homer}, Odysseus is away for twenty years, seven of them with Calypso, while Penelope keeps her suitors at bay by weaving a shroud by day and unweaving it by night.

\section{The Strogatz--Sprott linear model}\label{sec:classical}

We recall the linear model of Strogatz \cite{strogatz1988,strogatzbook}, in which Romeo's love for Juliet, $R(t)$, and Juliet's love for Romeo, $J(t)$, with negative values meaning hate, satisfy
\[
\dot R=aR+bJ,\qquad \dot J=cR+dJ .
\]
Here $(a,b)$ is Romeo's romantic style, his response to his own feelings and to Juliet's, and $(c,d)$ is Juliet's. Sprott \cite{sprott2004} names four styles: the eager beaver ($a,b>0$), the narcissistic nerd ($a>0>b$), the cautious lover ($a<0<b$) and the hermit ($a,b<0$); a partner with $a=0$ is out of touch with his own feelings. The origin, mutual apathy, is classified by the trace and determinant \cite{strogatzbook,sprott2004}. We call a coupling with $b>0>c$, in which Romeo warms to Juliet's love while she cools to his, a \emph{pursuit-and-withdrawal coupling}; when also $a=d=0$ the origin is a center, and feelings cycle through love and hate with frequency $\sqrt{-bc}$ \cite{strogatz1988}. Nonlinear extensions are developed in \cite{rinaldi1998,rinaldibook}.

\section{Dating as a suspension semiflow}\label{sec:model}

Let $T:X\to X$ be a map and $r:X\to(0,\infty)$ a \emph{roof}. The suspension space $X^r=\{(x,s):x\in X,\ 0\le s<r(x)\}$ is the region under the graph of $r$, with $(x,r(x))$ identified with $(T(x),0)$, and the suspension flow moves points upward at unit speed, jumping to $T(x)$ at the roof \cite{cfs1982}. Thus $T$ is the map between successive crossings of the base and $r$ the time between them: the reverse of a Poincaré section, building a flow from a map. Invariant measures, entropy and spectral properties of the flow can be read off from $T$ and $r$. In our setting the base point is the pair of feelings just after an encounter, $T$ applies fading over one separation and then the kick at the next encounter, and $r$ is the length of the separation.

The state $x=(R,J)\in\R^2$ records the two feelings immediately after an encounter. Between encounters each feeling relaxes exponentially toward a \emph{remembered image} $m=(R_\infty,J_\infty)$ at rates $\Lambda=\operatorname{diag}(\alpha,\beta)$ with $\alpha,\beta>0$, so that after a separation of length $s$ the feelings are
\begin{equation}\label{eq:fade}
\Phi_s(x)=m+e^{-\Lambda s}(x-m).
\end{equation}
Here $m=0$ is \emph{out of sight, out of mind}, and $m>0$ describes lovers who idealize an absent partner. At an encounter the feelings receive the bounded kick
\begin{equation}\label{eq:kick}
G(y)=y+k\odot\tanh(Ay),
\end{equation}
where $A$ is a real $2\times2$ matrix in the role of Strogatz's coefficients, $k=(k_R,k_J)>0$, and $\odot$ and $\tanh$ act componentwise; the saturation says that no single date changes a feeling by more than a bounded amount. The waiting time is a continuous \emph{roof function} $r:\R^2\to[r_{\min},r_{\max}]$ with $0<r_{\min}\le r_{\max}<\infty$.

\begin{definition}
The \emph{dating map} is $F(x)=G\bigl(\Phi_{r(x)}(x)\bigr)$. The \emph{love flow} is the suspension semiflow $\varphi_t$ of $F$ under $r$, for $t\ge0$, acting on $X^r=\{(x,s):x\in\R^2,\ 0\le s<r(x)\}$ by moving $(x,s)$ to $(x,s+t)$ until $s+t=r(x)$, at which time the point is sent to $(F(x),0)$. The observed feelings at the point $(x,s)$ are $\Psi(x,s)=\Phi_s(x)$.
\end{definition}
We use the term love flow for this forward evolution. The map $F$ need not be invertible. Where a two-sided measure-preserving system is required, one can suspend the natural extension of $(F,\mu)$ with the roof pulled back from the present state. This preserves base entropy and averages of present-state observables.

Lysander's remark that the course of true love never did run smooth is, in this model, an understatement: it is not even continuous.

Three roofs occur in the archetypes. When the lovers decide, they meet sooner the more they like each other: $r(x)=\clip\bigl(\tau_0e^{-\kappa(R+J)}\bigr)$, with $\clip$ restricting to $[r_{\min},r_{\max}]$ (even lovers must sleep, and some obligation eventually brings any two people together). When society decides, it separates most firmly those who love most: $r(x)=\clip\bigl(\tau_0e^{+\kappa(R+J)}\bigr)$. When the calendar decides, $r\equiv r_0$.

Two later sections extend this setting. In Section~\ref{sec:triangle} the roof is the minimum of two clocks. Section~\ref{sec:rankone} uses a \emph{generalized dating map} with kick $G(y)=Ly+k\odot\tanh(Ay)$, $L=\operatorname{diag}(1,\eta)$, $0\le\eta<1$, so that Juliet loses part of her feeling at the encounter; there her feeling does not fade between encounters ($\beta=0$), and the roof is unclipped, being bounded on the invariant region constructed there. Sections~\ref{sec:model}--\ref{sec:cross} use the basic setting.

\begin{lemma}[Absorbing box]\label{lem:box}
Let $q_R=e^{-\alpha r_{\min}}$ and $q_J=e^{-\beta r_{\min}}$. The box $B=\{x:|R-R_\infty|\le k_R/(1-q_R),\ |J-J_\infty|\le k_J/(1-q_J)\}$ is forward invariant under $F$, and every orbit enters each neighborhood of $B$ after finitely many encounters.
\end{lemma}
\begin{proof}
Since $|\tanh|\le1$ and $r\ge r_{\min}$, the first component of $F(x)$ satisfies $|F(x)_R-R_\infty|\le q_R|R-R_\infty|+k_R$, and similarly for $J$. The affine map $u\mapsto q_Ru+k_R$ has the attracting fixed point $k_R/(1-q_R)$, which gives both claims.
\end{proof}

Since $r\ge r_{\min}>0$, encounters cannot accumulate and $\varphi_t$ is defined for all $t\ge0$. By the Krylov–Bogolyubov theorem $F$ has invariant probability measures supported in $B$; for each such $\mu$, $\mu^r=(\mu\times\mathrm{Leb})|_{X^r}/\int r\,d\mu$ is invariant under the love flow, and ergodic when $\mu$ is \cite{cfs1982}. We write $\bar r=\int r\,d\mu$ for the mean waiting time.

\begin{remark}
By the Ambrose–Kakutani theorem \cite{ambrosekakutani1942}, every love story that never reaches the apathy equilibrium can be represented as a sequence of dates with waiting times in between. The representation is not unique, which is consistent with experience.
\end{remark}

\section{Four theorems and a proverb}\label{sec:theorems}

\subsection{Recovering the classical models}

\begin{theorem}[Constant-Texting Limit]\label{thm:texting}
Let the roof be $r\equiv\varepsilon$ and the kick strength be $k=\varepsilon\hat k$, and let $x(t)$ solve
\begin{equation}\label{eq:ode}
\dot x=-\Lambda(x-m)+\hat k\odot\tanh(Ax),\qquad x(0)=x_0 .
\end{equation}
For every $T>0$ there is $C$ such that the encounter states $x_n^\varepsilon=F^n(x_0)$ satisfy $\max_{0\le n\le T/\varepsilon}|x_n^\varepsilon-x(n\varepsilon)|\le C\varepsilon$.
\end{theorem}
\begin{proof}
Write $f(x)=-\Lambda(x-m)+\hat k\odot\tanh(Ax)$, which is globally Lipschitz with some constant $L$. Expanding $e^{-\Lambda\varepsilon}=I-\varepsilon\Lambda+O(\varepsilon^2)$ in \eqref{eq:fade} and then $\tanh(A\Phi_\varepsilon(x))=\tanh(Ax)+O(\varepsilon)$ in \eqref{eq:kick} gives $F(x)=x+\varepsilon f(x)+\varepsilon^2\eta_\varepsilon(x)$ with $\eta_\varepsilon$ bounded on compact sets uniformly in $\varepsilon\le1$. The dating map is therefore a consistent one-step method of order one for \eqref{eq:ode}, and it is stable because $|F(x)-F(y)|\le(1+\varepsilon L+O(\varepsilon^2))|x-y|$. The local errors $O(\varepsilon^2)$ accumulate over $T/\varepsilon$ steps to at most $C\varepsilon$ with $C$ proportional to $e^{LT}$ by the discrete Gronwall inequality, provided the orbit stays in a compact neighborhood of the exact solution, which follows by the same estimate for $\varepsilon$ small.
\end{proof}

\begin{figure}[t]
\centering
\includegraphics[width=0.95\textwidth]{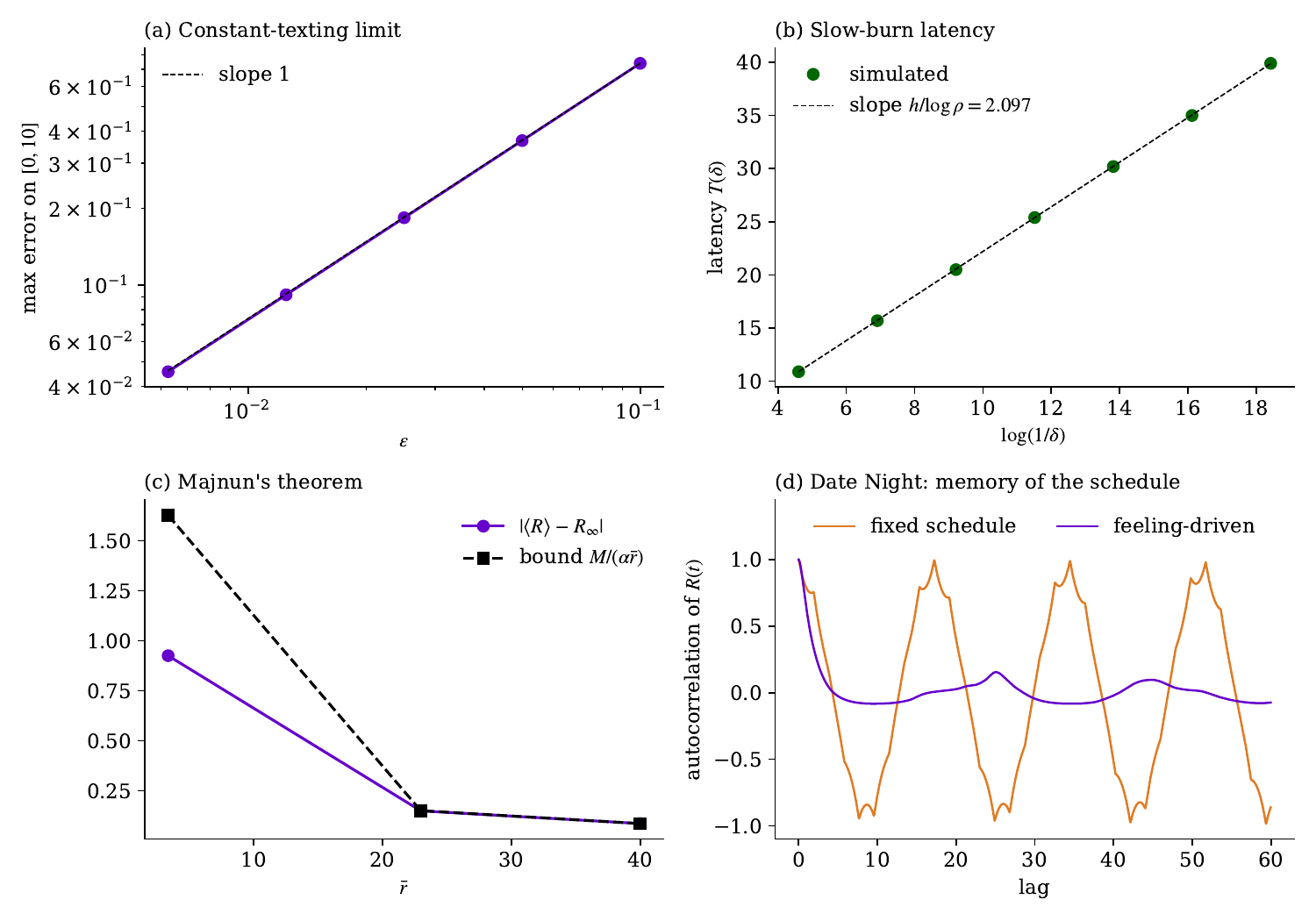}
\caption{Numerical verification. (a) First-order convergence in the constant-texting limit. (b) Latency of the love-grows archetype against $\log(1/\delta)$ with the predicted slope. (c) Majnun's bound and the actual deviation of the time-averaged feeling from the image. (d) Autocorrelation of $R(t)$ for the Romeo and Juliet coupling under a fixed schedule and under the feeling-driven schedule with the same mean waiting time.}
\label{fig:checks}
\end{figure}

Linearizing \eqref{eq:ode} at $m=0$ gives Strogatz's model with effective self-response $\hat k_Ra_{11}-\alpha$, and \eqref{eq:ode} itself belongs to the Rinaldi family: classical couples are couples in permanent contact. Numerically, for $\varepsilon=0.1,\dots,0.00625$ the maximal error on $[0,10]$ halves with $\varepsilon$, with fitted order $1.003$ (Figure~\ref{fig:checks}a).

\subsection{Schedules, memory and drama}

\begin{theorem}[Date Night Theorem]\label{thm:datenight}
If the roof is a constant $r_0$, then for every invariant measure $\mu$ of $F$ the love flow is not weakly mixing with respect to $\mu^r$.
\end{theorem}
\begin{proof}
The function $g(x,s)=e^{2\pi i s/r_0}$ on $X^r$ satisfies $g(\varphi_t(x,s))=e^{2\pi it/r_0}g(x,s)$; at the jump $(x,r_0)\mapsto(F(x),0)$ both sides agree because $e^{2\pi i}=1$. It is a non-constant eigenfunction with eigenvalue $1/r_0\neq0$, which excludes weak mixing.
\end{proof}

A couple who meets every Friday never forgets what day of the week it is, however chaotic their feelings. In general the flow has an eigenvalue $\theta$ exactly when $g(F(x))=e^{2\pi i\theta r(x)}g(x)$ has a non-trivial measurable solution \cite{cfs1982}, so feeling-dependent roofs can destroy this memory. For the Romeo and Juliet parameters of Section~\ref{sec:archetypes} (Figure~\ref{fig:checks}d), a fixed schedule equal to the mean waiting time keeps the autocorrelation of $R(t)$ above $0.98$ in absolute value at lags $40$--$60$, while the feeling-driven schedule reduces it several times, to a residual of at most $0.16$ (Section~\ref{sec:thermo}).

\begin{theorem}[Conservation of Drama]\label{thm:drama}
For an ergodic invariant measure $\mu$ of $F$, the metric entropy of the time-one map of the love flow is $h_{\mu^r}(\varphi_1)=h_\mu(F)/\bar r$.
\end{theorem}
\begin{proof}
This is Abramov's formula for suspension flows \cite{abramov1959}.
\end{proof}

\begin{corollary}[Long-Distance Lemma]
Two couples with the same dating map and the same drama per date, one of which waits twice as long between dates on average, generate drama per unit time in the ratio $2:1$.
\end{corollary}
\begin{proof}
By Theorem~\ref{thm:drama} the drama per unit time is $h_\mu(F)/\bar r$; the numerators are equal and the denominators are in the ratio $1:2$.
\end{proof}

When the transverse exponent $\lambda_F$ exists, dividing accumulated logarithmic growth by elapsed time gives $\lambda_F/\bar r$ along typical returns. This conversion excludes the clock direction.

\subsection{Average happiness}

\begin{theorem}[Average Happiness Formula]\label{thm:kac}
Let $\mu$ be an ergodic invariant measure of $F$. For $\mu^r$-almost every initial point, the time averages $\avg{R}=\lim_{T\to\infty}T^{-1}\int_0^TR(t)\,dt$ and $\avg{J}$ exist and
\begin{equation}\label{eq:kac}
\avg{R}=R_\infty+\frac{1}{\bar r}\int (R-R_\infty)\,\frac{1-e^{-\alpha r(x)}}{\alpha}\,d\mu(x),
\end{equation}
with the analogous formula for $\avg{J}$, where $R$ in the integrand denotes the first component of $x$.
\end{theorem}
\begin{proof}
The observable $\Psi_R(x,s)=R_\infty+(R-R_\infty)e^{-\alpha s}$ is bounded on the support of $\mu^r$, which lies over $B$. Birkhoff's theorem for the ergodic flow gives $\avg{R}=\int\Psi_R\,d\mu^r$ almost surely, and Fubini over the fibres gives $\int\Psi_R\,d\mu^r=\bar r^{-1}\int\int_0^{r(x)}\Psi_R(x,s)\,ds\,d\mu(x)$. The inner integral equals $R_\infty r(x)+(R-R_\infty)(1-e^{-\alpha r(x)})/\alpha$.
\end{proof}

Formula \eqref{eq:kac} computes a continuous-time average from encounter data alone; for the archetypes of Section~\ref{sec:archetypes} it agrees with direct time integration to ten digits in the regular cases and within $1.3\%$ in the chaotic one, reflecting finite sampling of a strange attractor.

\begin{corollary}[You Cannot Avoid Someone into Hating Them More]
Over one separation of any length, the integrated deviation of Romeo's feeling from his remembered image satisfies $\bigl|\int_0^{r}(R(s)-R_\infty)\,ds\bigr|\le|R-R_\infty|/\alpha$. When $R_\infty=0$, the total hatred accumulated while avoiding the partner is bounded independently of how long the avoidance lasts.
\end{corollary}
\begin{proof}
By \eqref{eq:fade}, $\int_0^r(R(s)-R_\infty)\,ds=(R-R_\infty)\int_0^re^{-\alpha s}\,ds=(R-R_\infty)(1-e^{-\alpha r})/\alpha$, whose absolute value is at most $|R-R_\infty|/\alpha$ for every $r\ge0$.
\end{proof}

\begin{proposition}[Absence Makes the Heart Grow Fonder, sharp form]\label{prop:absence}
The feeling with which Romeo arrives at the next encounter, $\tilde R(r)=R_\infty+(R-R_\infty)e^{-\alpha r}$, is strictly increasing in the length $r$ of the separation if and only if $R<R_\infty$, and strictly decreasing if and only if $R>R_\infty$.
\end{proposition}
\begin{proof}
$d\tilde R/dr=-\alpha(R-R_\infty)e^{-\alpha r}$.
\end{proof}

The proverb and its opposite are both true, on opposite sides of the remembered image: a lover who idealizes grows fonder in absence, one with $R_\infty=0$ forgets.

\section{Four schedules and response patterns}\label{sec:archetypes}

\begin{figure}[p]
\centering
\includegraphics[width=\textwidth]{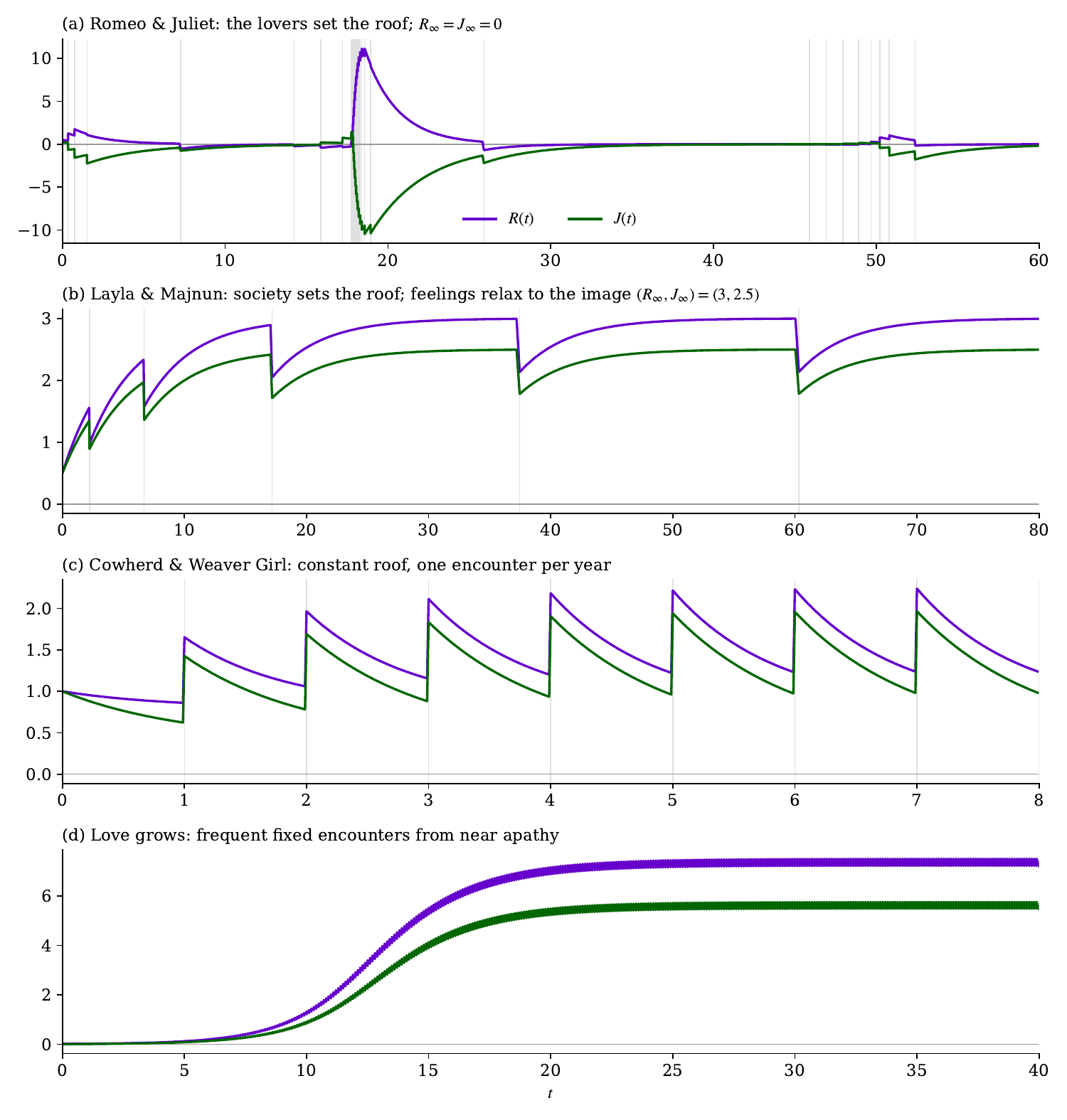}
\caption{Feelings in time for the four archetypes. Grey vertical lines mark encounters. In (a) the lovers control the roof and forget between dates; in (b) society controls the roof and both lovers idealize; in (c) the calendar controls the roof; in (d) encounters are frequent and fixed and the couple starts near apathy.}
\label{fig:archetypes}
\end{figure}

The archetypes differ only in who controls the roof and what feelings relax toward; their parameters are in Table~\ref{tab:params} and their trajectories in Figure~\ref{fig:archetypes}.

\begin{table}[t]
\centering\small
\begin{tabular}{@{}lllllll@{}}
\toprule
Archetype & Roof $r(x)$ & $(R_\infty,J_\infty)$ & $(\alpha,\beta)$ & $k$ & $A$\\
\midrule
Romeo \& Juliet & $\clip_{[0.01,20]}e^{-1.5(R+J)}$ & $(0,0)$ & $(0.5,0.3)$ & $1$ & $\begin{pmatrix}2&2\\-3&0.5\end{pmatrix}$\\[8pt]
Layla \& Majnun & $\clip_{[0.1,40]}e^{0.8(R+J)}$ & $(3,2.5)$ & $(0.25,0.25)$ & $1$ & $\begin{pmatrix}-0.6&0.2\\0.2&-0.6\end{pmatrix}$\\[8pt]
Cowherd \& Weaver Girl & $1$ & $(0.8,0.4)$ & $(1.2,1.0)$ & $1.2$ & $\begin{pmatrix}0.2&1\\0.8&0.2\end{pmatrix}$\\[8pt]
Love grows & $0.1$ & $(0,0)$ & $(0.4,0.5)$ & $0.3$ & $\begin{pmatrix}0.1&0.3\\0.2&0.05\end{pmatrix}$\\[8pt]
Romeo \& Layla & $\clip_{[0.1,40]}e^{0.8(R+J)}$ & $(0,2.5)$ & $(0.5,0.25)$ & $1$ & $\begin{pmatrix}-0.2&0.6\\0.4&-0.6\end{pmatrix}$\\
\bottomrule
\end{tabular}
\caption{Parameters of the four archetypes and of the mixed couple of Section~\ref{sec:cross}. The kick strength $k$ is the same for both partners.}
\label{tab:params}
\end{table}

\subsection{Romeo and Juliet: the lovers set the roof}

\begin{figure}[t]
\centering
\includegraphics[width=\textwidth]{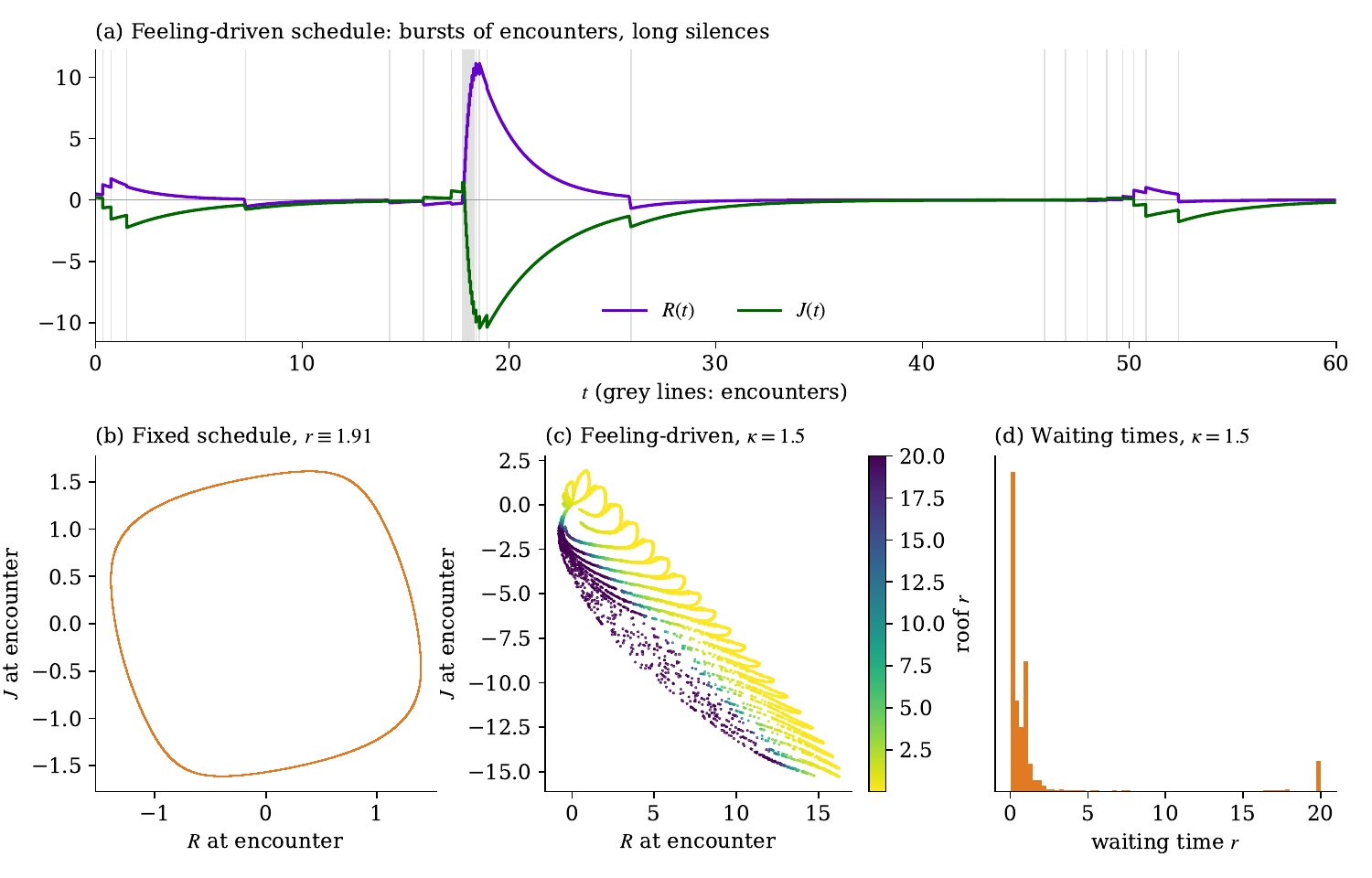}
\caption{The Romeo and Juliet archetype. (a) Feelings in time; grey lines mark encounters. (b) Encounter states for a fixed schedule with the same mean waiting time lie on an invariant circle. (c) With the feeling-driven roof the encounter states fill a strange attractor, colored by the waiting time that follows. (d) Distribution of waiting times.}
\label{fig:western}
\end{figure}

In the European tradition the lovers decide when to meet, and between meetings feelings fade to nothing. We take a pursuit-and-withdrawal coupling: Romeo's kick responds positively to both feelings, while Juliet, who has studied the classical model and knows how it ends, responds negatively to his ardor. The result is bursts of rapid encounters with violent swings, separated by long silences near apathy (Figure~\ref{fig:western}a), with a bimodal waiting-time distribution that has a separate mass at the ceiling $r_{\max}$ (Figure~\ref{fig:western}d).

\begin{proposition}[Joint scheduling and sensitivity, numerical]\label{prop:chaos}
For the Romeo and Juliet parameters with roof $\clip_{[0.01,20]}e^{-\kappa(R+J)}$, the largest Lyapunov exponent of the dating map, computed from three initial conditions with $2\times10^4$ iterates each, is $0.145$ for $\kappa=1.0$, $0.174$ for $\kappa=1.5$ and $0.053$ for $\kappa=2.0$, the three initial conditions agreeing to within $0.004$. The corresponding exponents per unit time are $0.090$, $0.091$ and $0.016$. For $\kappa=0$ and $\kappa=0.5$, and for every constant roof $r_0\in\{0.5,1,1.5,2,3,5\}$ as well as $r_0=\bar r=1.91$, the exponent is zero or negative to within $4\times10^{-4}$.
\end{proposition}

With the same mean waiting time, a fixed schedule gives a quasi-periodic relationship on an invariant circle, while a feeling-driven schedule gives a strange attractor (Figure~\ref{fig:western}b,c): the roof feeds back through fading, since a long separation means more forgetting. For $100$ couples with the coupling matrix, kick strength, fading rates and roof perturbed randomly by up to $10\%$, the exponent exceeds $0.02$ in $98\%$ of cases (median $0.156$), and never with a fixed schedule equal to the couple's mean waiting time (largest $1.1\times10^{-4}$). The effect is not robust to the \emph{shape} of the roof: exploratory scans with bounded sigmoidal roofs found no positive exponents.

\begin{conjecture}\label{conj:rj}
For the Romeo and Juliet coupling there is an open set of exponential roofs for which the dating map has a non-uniformly hyperbolic attractor with an SRB measure, while for every constant roof the attractor is a fixed point, a periodic orbit or an invariant circle. Characterizing the roofs that induce chaos is open.
\end{conjecture}

Section~\ref{sec:rankone} proves the existence of strange attractors with SRB measures for a closely related couple, in which Juliet sets the schedule and carries only a small fraction of her feeling from one date to the next.

\subsection{Layla and Majnun: society sets the roof}

In the story of Layla and Majnun separation is the substance of love. Society sets the roof, $r=\clip(e^{0.8(R+J)})$, and during separation each feeling relaxes to an idealized image, $(R_\infty,J_\infty)=(3,2.5)$; encounters are a reality check, with negative self-coefficients in $A$. Feelings rise toward the image, drop at each rare meeting, and the gaps lengthen (Figure~\ref{fig:archetypes}b).

\begin{theorem}[Majnun's Theorem]\label{thm:majnun}
Let $\mu$ be an ergodic invariant measure of $F$ and $M=\operatorname{ess\,sup}_\mu|R-R_\infty|$. Then
\[
|\avg{R}-R_\infty|\le\frac{M}{\alpha\,\bar r}.
\]
Consequently, along a family with $\bar r\to\infty$ and $M/\alpha$ uniformly bounded, the time average approaches the remembered value.
\end{theorem}
\begin{proof}
In \eqref{eq:kac}, $|(R-R_\infty)(1-e^{-\alpha r})/\alpha|\le M/\alpha$ $\mu$-almost everywhere.
\end{proof}

The beloved is loved best at infinite distance. For $\kappa=0.4$, $\bar r=3.36$ and $|\avg R-R_\infty|=0.926$ against the bound $1.628$; for $\kappa=0.8$, $\bar r=22.97$ and $0.1500$ against $0.1505$; for $\kappa\ge1.2$ the roof is pinned at $40$ and $0.08617$ meets the bound $0.08618$ (Figure~\ref{fig:checks}c). The bound is sharp because on the attracting orbit $R-R_\infty$ keeps one sign and $e^{-\alpha r}$ is negligible.

Europe has its own Majnun. Dante met Beatrice twice, nine years apart, and the courtly love of the troubadours follows the same pattern of a rarely seen lady whose response is, in our terms, a row of zeros in $A$. With a nine-year separation and a large remembered image, Majnun's Theorem says that what Dante loved, on average, was the image; the \emph{Vita Nuova} says the same at greater length.

\subsection{The Cowherd and the Weaver Girl: the calendar sets the roof}

The Cowherd and the Weaver Girl meet once a year: the roof is constant, $r_0=1$, and between meetings feelings relax to a modest remembered warmth.

\begin{theorem}[Magpie Bridge Theorem]\label{thm:magpie}
Suppose the roof is a constant $r_0$ and
\[
q=\bigl(1+\max(k_R,k_J)\,\|A\|_\infty\bigr)\,e^{-\min(\alpha,\beta)\,r_0}<1 .
\]
Then $F$ is a contraction in the maximum norm, it has a unique fixed point $x^*$ attracting every orbit at rate at most $q$, and the love flow has a unique periodic orbit, of period $r_0$, which attracts every trajectory. By Theorem~\ref{thm:datenight} the flow is not weakly mixing.
\end{theorem}
\begin{proof}
In the maximum norm $\Phi_{r_0}$ has Lipschitz constant $e^{-\min(\alpha,\beta)r_0}$, and since $|\tanh u-\tanh v|\le|u-v|$, $G$ has Lipschitz constant at most $1+\max(k_R,k_J)\|A\|_\infty$. The Banach fixed point theorem gives $x^*$, and the orbit of $(x^*,0)$ under the flow is periodic with period $r_0$; every other trajectory is attracted to it because its encounter states converge to $x^*$ and the fibre motion is identical.
\end{proof}

For the parameters of Table~\ref{tab:params}, $q=0.898$, $x^*=(2.245,1.973)$, and the observed contraction rate $0.473$ equals the spectral radius of $DF(x^*)$. The lovers settle into an exact annual sawtooth (Figure~\ref{fig:archetypes}c), peaking on the bridge and declining over the year.

\subsection{Love grows: arranged marriage}

The fourth archetype reverses the first: ``first marriage, then love.'' The couple starts near apathy, meets on a fixed frequent schedule ($r_0=0.1$) and receives small kicks with mutually positive responses. Love appears late and then grows in an S-shaped curve to a stable, unequal plateau (Figure~\ref{fig:archetypes}d). The latency is governed by $DF(0)=(I+\operatorname{diag}(k)A)\,e^{-\Lambda r_0}$, with eigenvalues $\rho=1.0488$ and $0.9063$, so apathy is a hyperbolic saddle.

\begin{proposition}[Slow-Burn Theorem]\label{prop:slowburn}
Suppose $m=0$, the roof is a constant $r_0$, and $DF(0)$ has real eigenvalues $\rho>1$ and $\sigma$ with $|\sigma|<\rho$. Let $u$ be a vector not parallel to the eigenvector of $\sigma$. There is $r_1>0$ such that, if $U$ is a neighborhood of the origin containing the ball $\{|x|\le r_1\}$ and $N(\delta)$ is the number of encounters needed for the orbit of $\delta u$ to leave $\overline U$, then $N(\delta)=\log(1/\delta)/\log\rho+O(1)$ as $\delta\to0$, provided every orbit starting in the compact set $Q$ defined in the proof eventually leaves $\overline U$ (for instance, $U$ the ball itself). The latency is therefore
\[
\mathcal T(\delta)=\frac{r_0}{\log\rho}\,\log\frac1\delta+O(1).
\]
\end{proposition}
\begin{proof}
Let $e_u$ and $e_s$ be eigenvectors of $DF(0)$ for $\rho$ and $\sigma$, write $x=a\,e_u+b\,e_s$, and use the norm $|x|=\max(|a|,|b|)$. Since $F$ is smooth with $F(0)=0$, there are $C,r_2>0$ with $F(x)=DF(0)x+g(x)$ and $|g(x)|\le C|x|^2$ for $|x|\le r_2$. Write $u=a_0e_u+b_0e_s$, with $a_0\neq0$ by hypothesis, fix $\gamma\ge\max(1,|b_0/a_0|)$, and let $K=\{|b|\le\gamma|a|\}$, a cone containing $u$. On $K$, $|x|\le\gamma|a|$.

\emph{Step 1: the cone is invariant near the origin.} For $x\in K$ with $|x|\le r\le r_2$,
\[
|a(F(x))-\rho a|\le C|x|^2\le C\gamma r\,|a|,\qquad |b(F(x))|\le|\sigma|\gamma|a|+C\gamma r\,|a| .
\]
Choose $r_1\le r_2$ so small that $|\sigma|+Cr_1+C\gamma r_1\le\rho-C\gamma^2r_1$ and $\rho'=\rho-C\gamma r_1>1$. Then for $|x|\le r_1$ we have $|a(F(x))|\ge\rho'|a|$ and $|b(F(x))|\le\gamma|a(F(x))|$, so $F(x)\in K$.

\emph{Step 2: the exit time from the ball.} Let $x_n=F^n(\delta u)$ and $a_n=a(x_n)$. As long as $|x_0|,\dots,|x_{n-1}|\le r_1$, Step 1 gives $x_j\in K$, $|a_{j+1}|\ge\rho'|a_j|$ and $a_{j+1}=\rho a_j(1+\epsilon_j)$ with $|\epsilon_j|\le(C\gamma/\rho)|x_j|\le(C\gamma^2/\rho)|a_j|$. Since $|a_j|\le\rho'^{-(n-1-j)}|a_{n-1}|\le\rho'^{-(n-1-j)}r_1$, the sum $\sum_{j<n}|\epsilon_j|$ is bounded by $(C\gamma^2r_1/\rho)\sum_{i\ge0}\rho'^{-i}$, a constant independent of $n$ and $\delta$, and so is $\sum_j|\log(1+\epsilon_j)|$ once $r_1$ is small. Hence $|a_n|=\delta|a_0|\rho^n e^{O(1)}$. The orbit leaves the ball $\{|x|\le r_1\}$ at the first $n_1$ with $|x_{n_1}|>r_1$; because $|a_n|\le|x_n|\le\gamma|a_n|$, this gives $n_1=\log(1/\delta)/\log\rho+O(1)$.

\emph{Step 3: from the ball to $\partial U$.} Every exit point $x_{n_1}$ lies in the compact set $Q=\{x\in K:\ r_1\le|x|\le Lr_1\}$, where $L$ is a Lipschitz constant of $F$ on the ball. For each $z\in Q$ let $n(z)$ be the first $n$ with $F^n(z)\notin\overline U$; by hypothesis $n(z)<\infty$, and since the complement of $\overline U$ is open, $n$ is bounded on a neighborhood of each $z$. By compactness $n\le n_Q$ on $Q$. Since the orbit stays in the ball, and hence in $U$, up to time $n_1$, we get $n_1\le N(\delta)\le n_1+n_Q$, which proves the claim. All constants depend on $u$ only through $a_0$ and $\gamma$, so they are uniform for $u$ in a compact set of vectors uniformly transverse to $e_s$.
\end{proof}

Halving initial interest delays love by a fixed amount, and dividing it by ten delays it by $r_0\log10/\log\rho\approx4.8$ time units. In simulations with exit threshold $\max(|R|,|J|)=1$ and $\delta$ from $10^{-2}$ to $10^{-8}$, the fitted slope of $\mathcal T$ against $\log(1/\delta)$ is $2.0986$, against the predicted $2.0974$ (Figure~\ref{fig:checks}b). In the constant-texting picture the growth rate is $\log\rho/r_0=0.477$: it takes about $\log(1/\text{initial interest})$ units of time to fall in love.

\section{Marriage: love first, or love later?}\label{sec:marriage}

We now compare the love-grows couple with one who loves first and marries later, and add the families. The couple is married, so $r_0=0.1$; the coupling is the love-grows row of Table~\ref{tab:params}, which is \emph{cooperative} (every entry of $A$ is non-negative); and $m=0$. A \emph{love marriage} starts in the honeymoon, $x_L(0)=(12,10)$; an \emph{arranged marriage} starts near apathy, $x_A(0)=\delta v$ with $\delta=0.02$ and $v$ the positive unstable eigenvector of $DF(0)$ with larger component $1$. The families enter the kick as a bias $f\in\R^2$,
\begin{equation}\label{eq:family}
G_f(y)=y+k\odot\tanh(Ay+f),
\end{equation}
which we call the in-law term: $f>0$ is encouragement applied at every encounter, $f<0$ is disapproval. We write $F_f$ for the corresponding dating map and order $\R^2$ componentwise.

\begin{lemma}[Cooperative couples]\label{lem:monotone}
If every entry of $A$ is non-negative and the roof is constant, then $F_f$ is order preserving, $x\le y\Rightarrow F_f(x)\le F_f(y)$, and it is increasing in the families, $f\le f'\Rightarrow F_f(x)\le F_{f'}(x)$ for all $x$. Moreover $F_{-f}(-x)=-F_f(x)$.
\end{lemma}
\begin{proof}
The Jacobian $DF_f=(I+\operatorname{diag}(k)\,S\,A)\,e^{-\Lambda r_0}$, where $S$ is the diagonal matrix of values of $\operatorname{sech}^2$, has non-negative entries everywhere, and integrating along the segment from $x$ to $y$ gives the first claim. The second follows because $\tanh$ is increasing and $k>0$, and the third because $\tanh$ and $\Phi_{r_0}$ are odd when $m=0$.
\end{proof}

\begin{theorem}[No-Overtaking Theorem]\label{thm:noovertake}
Let $F=F_f$ satisfy the hypotheses of Lemma~\ref{lem:monotone}, let $x^*$ be a fixed point, and let $x_A(0)\le x^*\le x_L(0)$. Then $x_A(n)\le x^*\le x_L(n)$ for every $n$. If in addition $F(x_A(0))\ge x_A(0)$, $F(x_L(0))\le x_L(0)$, and $x^*$ is the only fixed point of $F$ in the order interval $[x_A(0),x_L(0)]$, then $x_A(n)$ increases and $x_L(n)$ decreases to $x^*$.
\end{theorem}
\begin{proof}
The first claim is induction with Lemma~\ref{lem:monotone} applied to $x_A(n)\le x^*=F(x^*)\le x_L(n)$. Under the additional hypotheses, monotonicity gives $x_A(n+1)=F(x_A(n))\ge F(x_A(n-1))=x_A(n)$, so $x_A(n)$ is increasing and bounded by $x^*$; its limit is a fixed point by continuity and lies in the order interval, hence equals $x^*$. The argument for $x_L(n)$ is symmetric.
\end{proof}

\begin{figure}[t]
\centering
\includegraphics[width=\textwidth]{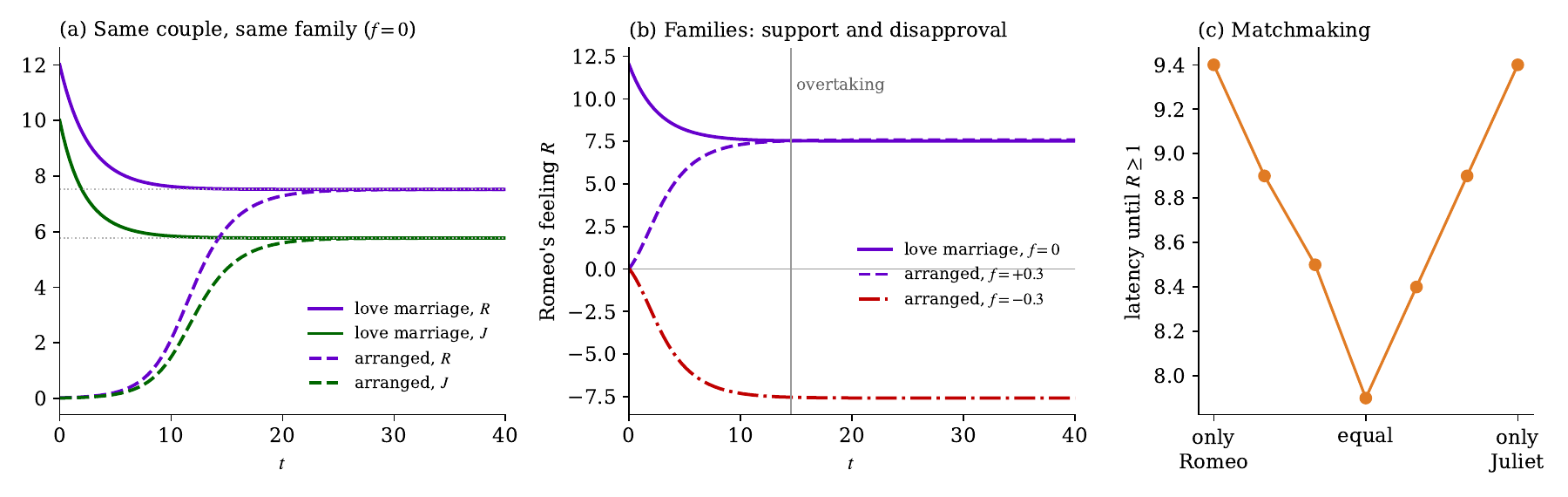}
\caption{Marriage. (a) Love marriage (solid) and arranged marriage (dashed) for the same couple and the same families converge to the same plateau (dotted) from opposite sides. (b) An arranged marriage with supportive families ($f=+0.3$) overtakes a love marriage without them; with disapproving families ($f=-0.3$) the arranged couple converges to stable mutual hostility. (c) Latency of love against the direction of initial interest at fixed size.}
\label{fig:marriage}
\end{figure}

So with the same couple and families, the love marriage leads at every encounter and its lead tends to zero: the arranged marriage catches up but never overtakes. For $f=0$ the fixed points are $0$ and $\pm x^*$ with $x^*=(7.518,5.768)$ (Corollary~\ref{cor:trichotomy}); the hypotheses of the second part hold, and the gap at $t=60$ is below $10^{-7}$ (Figure~\ref{fig:marriage}a). The empirical literature is mixed in the same way: a small, often-quoted study found love growing in arranged marriages and declining in love marriages \cite{guptasingh1982}, a later one found similar levels in both \cite{regan2012}, and equifinality fits both, depending on when one looks. The love marriage approaches the plateau at rate $-\log\rho(DF(x^*))/r_0=0.370$, a \emph{honeymoon half-life} of $1.87$ time units; if the unit is a year, with a significant encounter about every five weeks, this is about twenty-two months, a number we report without comment.

\begin{theorem}[Mother-in-Law Theorem]\label{thm:inlaw}
Under the hypotheses of Lemma~\ref{lem:monotone}, if $f\le f'$ then $F_f^n(x)\le F_{f'}^n(x)$ for every initial state $x$ and every $n\ge0$. In particular, starting from exact apathy, $F_f^n(0)$ is non-decreasing in $n$ for $f\ge0$, converges to the least non-negative fixed point $x^*_f$ of $F_f$, and $x^*_f\le x^*_{f'}$.
\end{theorem}
\begin{proof}
By induction, $F_f^{n+1}(x)=F_f(F_f^n(x))\le F_f(F_{f'}^n(x))\le F_{f'}(F_{f'}^n(x))$, using first that $F_f$ is order preserving and then that $F_f\le F_{f'}$. For $f\ge0$, $F_f(0)=k\odot\tanh(f)\ge0$, so the orbit of $0$ is non-decreasing, and it is bounded by Lemma~\ref{lem:box}; its limit is a fixed point, and it lies below every non-negative fixed point $y$ because $0\le y$ implies $F_f^n(0)\le y$.
\end{proof}

Family encouragement never reduces love; its main effect is on timing. With $f=(0.3,0.3)$ the latency until $R\ge1$ from $\delta v$ falls from $8.3$ to $1.0$, while the plateau rises only from $(7.518,5.768)$ to $(7.586,5.947)$. Overtaking requires different families: an arranged marriage with $f=(0.3,0.3)$ overtakes a love marriage with $f=0$ in Juliet's feeling at $t=10.7$ and in Romeo's at $t=14.5$ (Figure~\ref{fig:marriage}b).

\begin{corollary}[Montague--Capulet Effect]
Under the hypotheses of Lemma~\ref{lem:monotone} with $f\ge0$, $F_{-f}^n(0)=-F_f^n(0)\to-x^*_f$. A couple that starts at exact apathy under disapproving families converges to stable mutual hostility, of the same magnitude as the love it would have reached under families that approve to the same degree.
\end{corollary}
\begin{proof}
Iterate the identity $F_{-f}(-x)=-F_f(x)$ of Lemma~\ref{lem:monotone} from $x=0$ and apply Theorem~\ref{thm:inlaw}.
\end{proof}

Near apathy, disapproval chooses the sign of the outcome. The effect persists from $\delta v$, which with $f=(-0.3,-0.3)$ converges to $(-7.586,-5.947)$. This is presumably why Romeo and Juliet, whose families were the original $f<0$, could not afford an arranged marriage and took control of the roof themselves.

\begin{corollary}[Matchmaker's Lemma]
Under the hypotheses of Proposition~\ref{prop:slowburn}, suppose that $DF(0)$ has positive entries, and let $\ell$ be its left eigenvector for $\rho$, which is positive by the Perron--Frobenius theorem. For initial interests $\delta u$ with $u\ge0$ and $\max(u_1,u_2)=1$, the number of encounters before love appears is $\log\bigl(1/(\delta\,\ell\cdot u)\bigr)/\log\rho+O(1)$, uniformly for a common neighborhood satisfying the escape hypothesis uniformly over these directions. If also $A\ge0$ entrywise and $U$ is a ball in the maximum norm, $u=(1,1)$ minimizes the exit time, allowing ties.
\end{corollary}
\begin{proof}
In the proof of Proposition~\ref{prop:slowburn}, $a_0=\ell\cdot u/\ell\cdot e_u$, and the constants are uniform over the compact set $\{u\ge0,\ \max(u_1,u_2)=1\}$, which is uniformly transverse to $e_s$ because the components of $e_s$ have opposite signs, as for any positive $2\times2$ matrix (see the proof of Theorem~\ref{thm:friendzone}). Hence $N=\log(1/(\delta\,\ell\cdot u))/\log\rho+O(1)$ uniformly in $u$. For the additional claim, $0\le\delta u\le\delta(1,1)$. Lemma~\ref{lem:monotone} preserves this ordering at every iterate since the origin is fixed. The maximum norm preserves it on the positive cone, so whenever the smaller orbit leaves the closed ball the larger one has already exited or exits at that step.
\end{proof}

The asymptotic formula alone cannot rank the directions of initial interest, because their effect on it is of the same order as the bounded remainder; the ranking comes from monotonicity. A matchmaker should therefore not rely on one enthusiastic party: with the stronger interest fixed, any interest on the other side can only shorten the wait. For $\delta=0.02$ the simulated latency is $7.9$ for $u=(1,1)$ and $9.4$ when one partner alone is interested (Figure~\ref{fig:marriage}c).

Between love and hostility lies a third possibility: apathy is a saddle, and along its stable direction (eigenvalue $0.9063$) some couples drift into apathy and stay there.

\begin{theorem}[Friend-Zone Manifold]\label{thm:friendzone}
Suppose $m=0$, $f=0$, the roof is constant, every entry of $A$ is positive, $k_Rk_J(a_{12}a_{21}-a_{11}a_{22})<1$, and the origin is a hyperbolic saddle of $F$. Then $F$ is injective, and the stable manifold $W^s(0)$ is an injectively immersed $C^1$ curve through the origin, symmetric under $x\mapsto-x$, tangent to an eigenvector whose two components have opposite signs, and \emph{unordered}: it contains no two distinct points $x\le y$.
\end{theorem}
\begin{proof}
The entries of $DF(x)=(I+\operatorname{diag}(k)SA)e^{-\Lambda r_0}$, with $S$ the diagonal matrix of values of $\operatorname{sech}^2$, are positive. For injectivity, the mean value theorem applied to each component of $\tanh$ gives $G(y)-G(y')=(I+\operatorname{diag}(k)DA)(y-y')$ with $D=\operatorname{diag}(d_1,d_2)$, $d_i\in[0,1]$, and
\[
\det(I+\operatorname{diag}(k)DA)=1+k_Rd_1a_{11}+k_Jd_2a_{22}+k_Rk_Jd_1d_2(a_{11}a_{22}-a_{12}a_{21})>0
\]
by hypothesis, so $G$ is injective; $\Phi_{r_0}$ is linear and invertible, hence $F$ is injective, and $\det DF>0$ everywhere. By the Perron–Frobenius theorem the positive matrix $DF(0)$ has a positive eigenvector for its dominant eigenvalue $\rho$, which is therefore the unstable one, and a positive left eigenvector $\ell$; the eigenvector for the other eigenvalue cannot lie in the closed positive cone, so its components have opposite signs. The stable manifold theorem gives a local stable manifold that is a $C^1$ curve, and $W^s(0)$ is the increasing union of its preimages under the diffeomorphisms $F^n:\R^2\to F^n(\R^2)$, hence an injectively immersed $C^1$ curve; oddness of $F$ gives the symmetry. Suppose $x\le y$ are distinct points of $W^s(0)$ and let $d_n=F^n(y)-F^n(x)$. Since $d_{n+1}=\int_0^1DF(F^n(x)+t\,d_n)\,dt\;d_n$ and the matrix has positive entries, $d_n$ lies in the positive cone for every $n\ge1$. Both orbits converge to $0$, so for large $n$ the averaged Jacobian is close to $DF(0)$, and by continuity of $(z,v)\mapsto\ell\cdot DF(z)v$ on the compact set of non-negative unit vectors, $\ell\cdot d_{n+1}\ge(\rho-\epsilon)\,\ell\cdot d_n$ with $\rho-\epsilon>1$. Hence $\ell\cdot d_n\to\infty$, which contradicts $d_n\to0$.
\end{proof}

For planar monotone maps, convergence of bounded orbits is known under injectivity and orientation conditions \cite{demottoni1981,smith1986,hirschsmith2005}. In our setting the argument is short, and we give it in full.

\begin{theorem}[Every Couple Ends Somewhere]\label{thm:settle}
Suppose the roof is constant, every entry of $A$ is positive and $k_Rk_J(a_{12}a_{21}-a_{11}a_{22})<1$. Then for every family bias $f$ and every image $m$, every orbit of $F_f$ is eventually monotone in each component and converges to a fixed point.
\end{theorem}
\begin{proof}
As in the proof of Theorem~\ref{thm:friendzone}, $F=F_f$ is injective, $DF$ has positive entries and $\det DF>0$; in particular $x\le y$, $x\ne y$ implies $F(x)<F(y)$ in both components. Write $x\triangleleft y$ if $x_1<y_1$ and $x_2>y_2$. We claim that $x\triangleleft y$ excludes $F(y)_1\le F(x)_1$, $F(y)_2\ge F(x)_2$. Let $w=(x_1,y_2)$ and $z=(y_1,x_2)$, let $\sigma_1$ run from $w$ to $y$ to $z$ and $\sigma_2$ from $w$ to $x$ to $z$ along the sides of the rectangle. Along each path one coordinate increases at a time, so both components of $F\circ\sigma_i$ increase strictly, and $F\circ\sigma_i$ is the graph of a continuous increasing function $g_i$ on $[F(w)_1,F(z)_1]$. The two graphs meet only at their endpoints because $F$ is injective, so $g_2-g_1$ has one sign on the open interval. At the left endpoint the slopes of $g_1$ and $g_2$ are $\partial_1F_2/\partial_1F_1$ and $\partial_2F_2/\partial_2F_1$ at $w$, and the second is larger because $\det DF(w)>0$; hence $g_1<g_2$ near that endpoint and therefore on the whole open interval. Now $F(y)=(a,g_1(a))$ and $F(x)=(b,g_2(b))$, and if $a\le b$ then $F(y)_2=g_1(a)<g_2(a)\le g_2(b)=F(x)_2$, which proves the claim.

Let $x_n=F^n(x_0)$. If $x_n\le x_{n+1}$ or $x_{n+1}\le x_n$ for some $n$, monotonicity of $F$ propagates the inequality to all later times. Otherwise, for every $n$, either $x_n\triangleleft x_{n+1}$ or $x_{n+1}\triangleleft x_n$, and by the claim the alternative that holds for one $n$ holds for the next; so the first components move in one direction and the second in the other. In all cases the orbit is eventually monotone in each component; it is bounded by Lemma~\ref{lem:box}, so it converges, and its limit is a fixed point by continuity.
\end{proof}

\begin{corollary}[Love, Hostility, or the Friend Zone]\label{cor:trichotomy}
For the love-grows couple with $f=0$, the fixed points of $F$ are exactly $0$ and $\pm x^*$, with $x^*=(7.518,5.768)$ attracting. Every couple converges to mutual love $x^*$, to mutual hostility $-x^*$, or to apathy; the couples that converge to apathy are exactly those on the friend-zone curve $W^s(0)$, whose complement is the union of the two open basins. If $y\ge x$, $y\neq x$, for some $x\in W^s(0)$, then $y$ ends in love.
\end{corollary}
\begin{proof}
The hypotheses of Theorems~\ref{thm:friendzone} and~\ref{thm:settle} hold, since $A>0$ and $k_Rk_J(a_{12}a_{21}-a_{11}a_{22})=0.005$. Every fixed point lies in the box $B$ of Lemma~\ref{lem:box}. In interval arithmetic, a subdivision of a rectangle containing $B$ into $81$ boxes, with a mean-value exclusion test and the Krawczyk existence and uniqueness test \cite{tucker2011} on each, shows that $F(x)=x$ has exactly three solutions there, enclosed within $10^{-9}$ of $0$ and $\pm(7.5180216764,5.7682850438)$, and the Jury conditions on enclosures of $DF$ show that $\pm x^*$ are attracting and $0$ is a saddle. By Theorem~\ref{thm:settle} every orbit converges to one of the three, the basins of $\pm x^*$ are open, and $W^s(0)$ is by definition the set of points converging to $0$. Finally, if $y\ge x\in W^s(0)$ and $y\ne x$, then $y\notin W^s(0)$ because $W^s(0)$ is unordered, and $\lim F^n(y)\ge\lim F^n(x)=0$, which leaves $x^*$.
\end{proof}

\begin{figure}[t]
\centering
\includegraphics[width=0.95\textwidth]{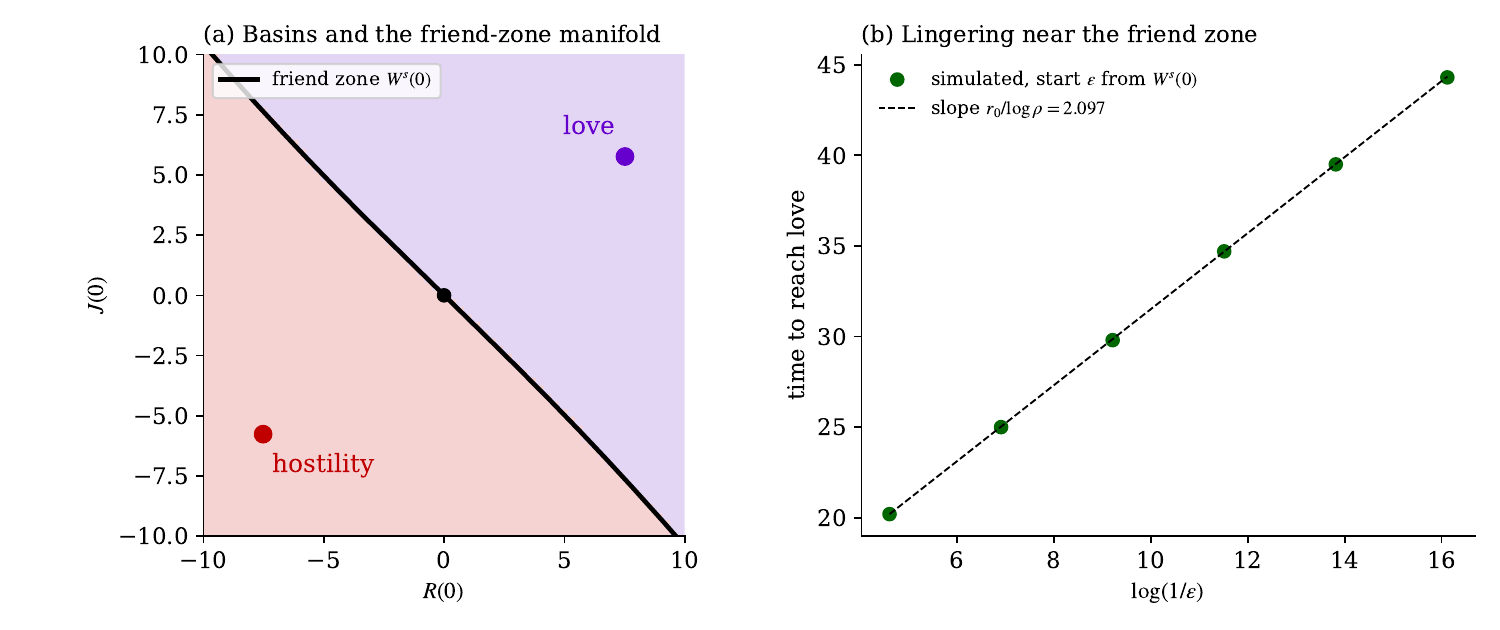}
\caption{The friend zone. (a) Initial states that end in love (violet) and in mutual hostility (pink) for the love-grows couple, separated by the stable manifold of apathy. (b) Time needed to reach love from a distance $\varepsilon$ to the friend zone.}
\label{fig:friendzone}
\end{figure}

The stable eigenvector is proportional to $(-1,0.973)$: in the friend zone one partner's warmth exactly offsets the other's coolness. We computed $W^s(0)$ by inverse iteration from $\pm10^{-6}$ out to $|x|_\infty\approx14.6$; all $344$ computed points return to within $2\times10^{-10}$ of the origin, no two are ordered, and of the $61\times61$ grid states in $[-10,10]^2$ off the origin exactly half end in love, as the symmetry $x\mapsto-x$ requires (Figure~\ref{fig:friendzone}a). Almost nobody is in the friend zone, but those near it stay near it: from distance $\varepsilon$, at $(-2.52,2.47)$, love takes time $(r_0/\log\rho)\log(1/\varepsilon)+O(1)$, the orbit first following the curve to apathy; the simulated slope is $2.096$ against $2.097$ (Figure~\ref{fig:friendzone}b).

\section{Three is a crowd: Khosrow, Shirin and Farhad}\label{sec:triangle}

Sprott showed that love triangles can be chaotic in continuous time \cite{sprott2004}; the suspension framework asks what each suitor's \emph{schedule} contributes.

The state has four feelings, $x=(K,S_K,H,S_F)$: Khosrow's for Shirin, hers for him, Farhad's for Shirin and hers for Farhad. Farhad comes down from the mountain every $P=2$ time units; Khosrow, after each visit, returns after $r_K(x)=\clip_{[0.2,10]}e^{-K}$, sooner when warm. The event state is $z=(x,\theta_K,\theta_F)$, with $\theta_K,\theta_F$ the times to each suitor's next visit; the event map $E$ advances to the earlier visit, fades all four feelings by \eqref{eq:fade} and applies that visitor's kick. Its roof is $\min(\theta_K,\theta_F)$, so the triangle is again a suspension semiflow. At Khosrow's visits only his pair changes,
\[
K^+=\tilde K+\tanh\bigl(b_K\tilde S_K+j\tilde S_F\bigr),\qquad S_K^+=\tilde S_K+\tanh(\tilde K),
\]
where $b_K=-1$ makes Khosrow fickle (Shirin's devotion cools him) and $j\ge0$ is his jealousy, which warms him when Shirin warms to Farhad. At Farhad's visits $H^+=\tilde H+\tanh(0.3\tilde H+\tilde S_F)$ and $S_F^+=\tilde S_F+\tanh(0.5\tilde H-0.5\tilde S_F)$. The images are $m=(0,1,3,0)$ (Khosrow forgets, Shirin keeps a modest image of Khosrow and none of Farhad, Farhad idealizes) and the fading rates $(0.6,0.2,0.1,0.3)$.

\begin{lemma}[Farhad's Autonomy]\label{lem:farhad}
Observed at his own visits, Farhad's pair $(H,S_F)$ evolves by the constant-roof dating map $(H,S_F)\mapsto G_F\bigl(\Phi_P(H,S_F)\bigr)$, independently of Khosrow, of his calendar and of $j$. If $j=0$, the pair $(K,S_K)$ observed at Khosrow's visits is likewise autonomous, and the triangle is the product of two independent couples.
\end{lemma}
\begin{proof}
Fading is a semigroup acting componentwise, $\Phi_s\circ\Phi_t=\Phi_{s+t}$, so interrupting a separation by a visit of the other suitor, whose kick does not touch the pair in question, has no effect on that pair. Farhad's kick reads only $(H,S_F)$ and his calendar is fixed. When $j=0$ Khosrow's kick reads only $(K,S_K)$, and his calendar depends only on $K$.
\end{proof}

Nothing Khosrow does can change Farhad's love. Farhad's map has the attracting fixed point $(8.506,2.208)$ with spectral radius $0.820$, so his feelings become $P$-periodic, and \eqref{eq:kac} gives $\avg H=7.990$, matching the full simulation to five digits for every $j$. For $j=0$ the couple's averages with and without Farhad agree to six digits, $(\avg K,\avg{S_K})=(-0.426,0.511)$.

\begin{theorem}[Farhad's Clock]\label{thm:farhadclock}
For every invariant measure of the event map, the triangle flow is not weakly mixing; it has the eigenvalue $1/P$.
\end{theorem}
\begin{proof}
At the point reached time $s$ after the event state $z$, let $g=\exp\bigl(2\pi i(P-\theta_F+s)/P\bigr)$. Between events $g$ rotates at the constant rate $2\pi/P$. At Khosrow's visits $\theta_F$ is reduced by the elapsed time and $s$ is reset, which leaves $g$ unchanged, and at Farhad's visits the phase passes from $1$ to $0$, which also leaves $g$ unchanged. Hence $g\circ\varphi_t=e^{2\pi it/P}g$.
\end{proof}

However chaotic the triangle, it never forgets the timetable of the man on a fixed schedule: a date night kept by one of three people.

\begin{corollary}[Removing the Rival Cures Jealousy]
If $S_F(0)=0$ and Farhad never visits, then $S_F\equiv0$, and the dynamics of Khosrow and Shirin coincide with those of the triangle with $j=0$.
\end{corollary}
\begin{proof}
$S_F$ relaxes to its image $0$ and is never kicked, so the jealousy term $j\tilde S_F$ vanishes identically.
\end{proof}

\begin{proposition}[Jealousy and sensitivity, numerical]\label{prop:jealousy}
The largest Lyapunov exponent of the event map, computed with perturbations of $(x,\theta_K,\theta_F)$, is $1.4\times10^{-4}$ for $j=0$, that is, zero to numerical precision, and $0.104$, $0.126$, $0.169$, $0.191$, $0.200$ and $0.210$ for $j=0.5,1.0,\dots,3.0$. For $j=1.5$ three initial conditions agree to within $3\times10^{-4}$, and with a mean interval of $0.605$ between visits the exponent per unit time is $0.279$.
\end{proposition}

\begin{proposition}[The Rival Effect, numerical]
As Khosrow's jealousy increases from $j=0$ to $j=3$ in steps of $0.5$, Shirin's time-averaged love for Khosrow increases monotonically, $\avg{S_K}=0.511$, $0.879$, $1.759$, $2.661$, $3.486$, $4.235$, $4.985$, and Khosrow's increases from $\avg K=-0.426$ to $0.226$, while Farhad's averages remain $\avg H=7.990$ and $\avg{S_F}=1.661$ for every $j$.
\end{proposition}

Both propositions are robust: for $50$ triangles with every coefficient, image and fading rate perturbed by up to $10\%$, none is chaotic without jealousy (largest exponent $3.9\times10^{-4}$), all are chaotic with $j=1.5$ (median $0.170$), and jealousy raises Shirin's average love for Khosrow in every case, by a median factor of $5.9$.

\begin{figure}[t]
\centering
\includegraphics[width=\textwidth]{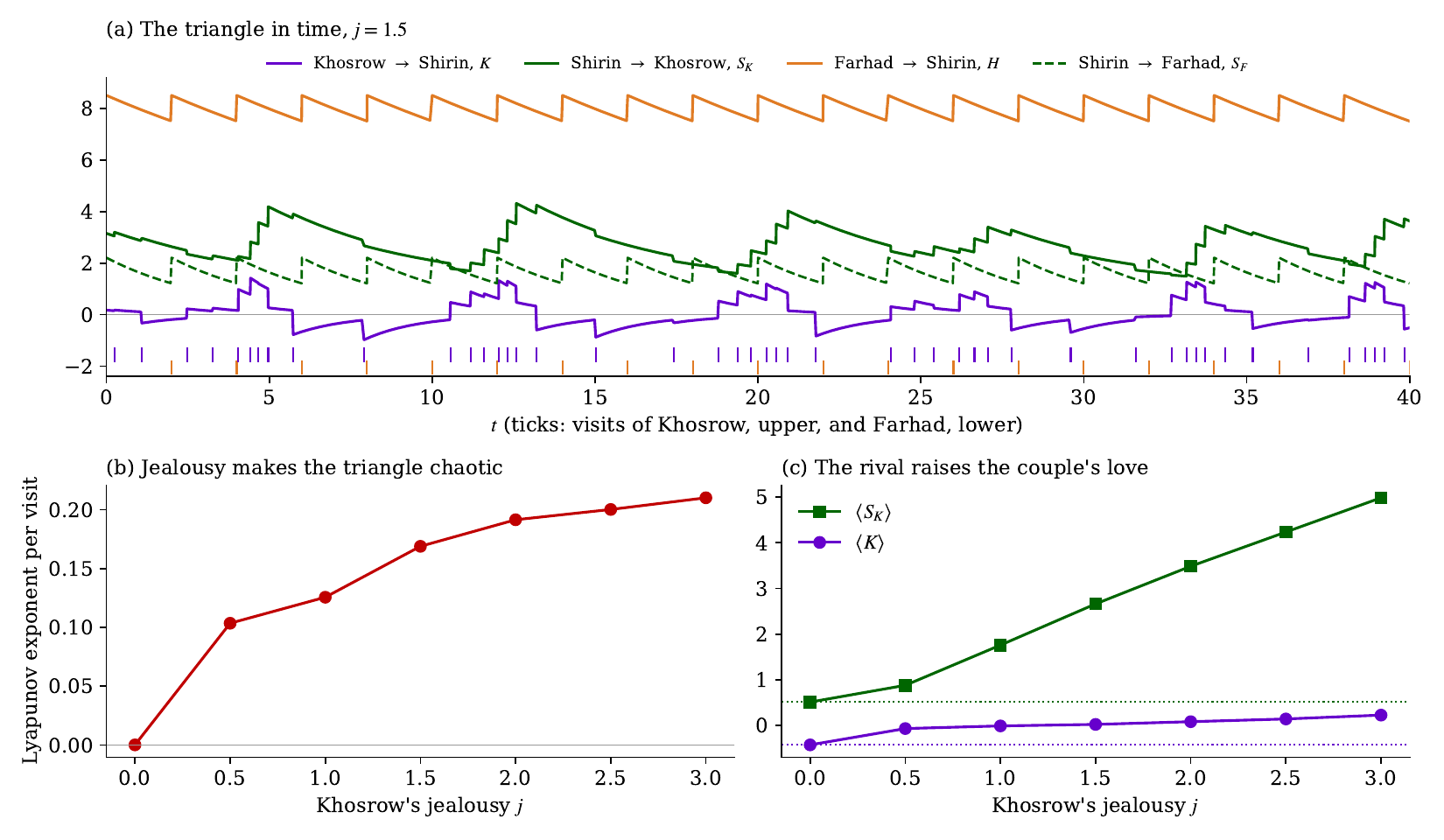}
\caption{Khosrow, Shirin and Farhad. (a) The four feelings for $j=1.5$; ticks mark the visits of Khosrow (upper row) and Farhad (lower row). (b) The Lyapunov exponent of the event map against Khosrow's jealousy. (c) Time-averaged love of the couple against jealousy; dotted lines show the values without Farhad.}
\label{fig:triangle}
\end{figure}

Farhad, who receives nothing, makes the couple happier (Figure~\ref{fig:triangle}). Without a rival Khosrow mildly dislikes Shirin on average; with jealousy and a rival on a fixed schedule he makes about seven visits in ten, and both love more. In the poem Khosrow removes Farhad with false news of Shirin's death; by the corollary, this returns him to $j=0$, where his average feeling is negative, so the model advises against it.

\section{When Romeo meets Layla}\label{sec:cross}

\begin{figure}[h]
\centering
\includegraphics[width=\textwidth]{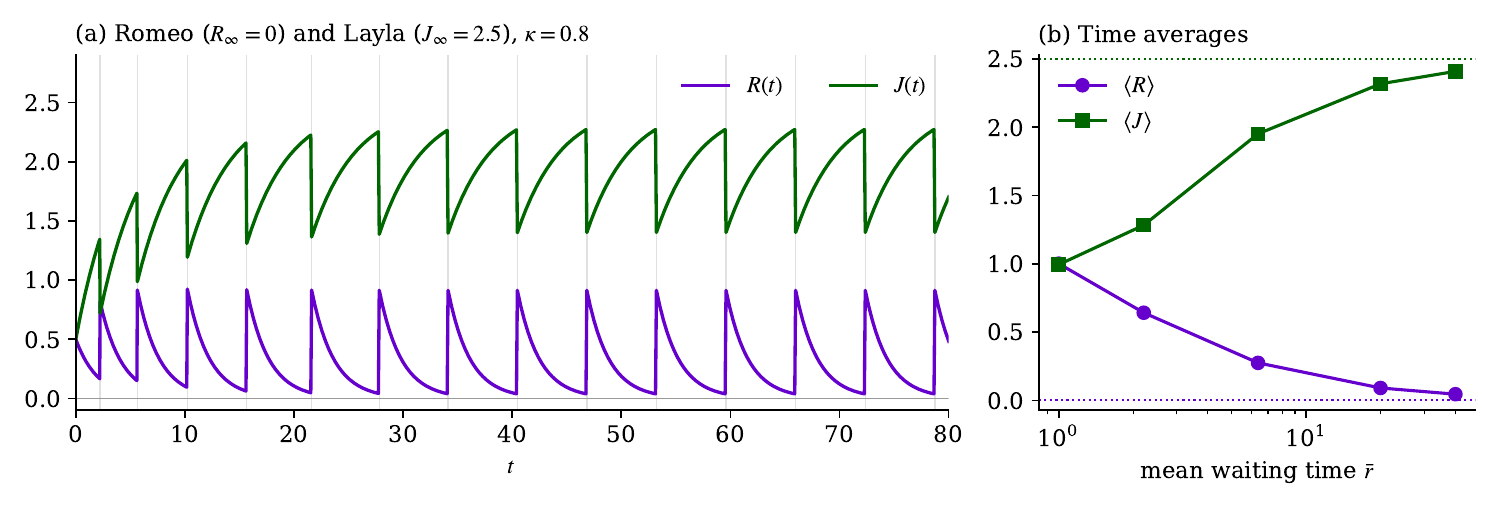}
\caption{Romeo (forgets) and Layla (idealizes). (a) Feelings in time for $\kappa=0.8$. (b) Time averages against the mean waiting time; dotted lines mark the remembered images.}
\label{fig:cross}
\end{figure}

The most instructive couple is mixed: a Romeo who forgets ($R_\infty=0$, $\alpha=0.5$) and a Layla who idealizes ($J_\infty=2.5$, $\beta=0.25$), with society setting the roof. Majnun's Theorem for each partner gives $|\avg R|\le M_R/(\alpha\bar r)$ and $|\avg J-J_\infty|\le M_J/(\beta\bar r)$: separation makes one partner forget and the other fall harder. At $\kappa=0$ the roof is constant and the averages nearly coincide; at $\kappa=1.6$ it sits at its ceiling, and Romeo's average is $0.045$ against Layla's $2.41$ (Table~\ref{tab:cross}, Figure~\ref{fig:cross}).

The same mechanism is already in Homer: Penelope has a large remembered image and zero net kick from the suitors, while Odysseus, for much of the separation, has an image near zero.

\begin{table}[h]
\centering\small
\begin{tabular}{@{}cccc@{}}
\toprule
$\kappa$ & $\bar r$ & $\avg R$ & $\avg J$\\
\midrule
0.0 & 1.00 & 1.002 & 0.994\\
0.4 & 2.20 & 0.642 & 1.283\\
0.8 & 6.38 & 0.275 & 1.952\\
1.2 & 19.94 & 0.091 & 2.319\\
1.6 & 40.00 & 0.045 & 2.409\\
\bottomrule
\end{tabular}
\caption{Romeo and Layla: time-averaged feelings, computed from formula \eqref{eq:kac}, as the separation strength grows.}
\label{tab:cross}
\end{table}

\section{Juliet sets the schedule: provably strange love}\label{sec:rankone}

\begin{figure}[t]
\centering
\includegraphics[width=\textwidth]{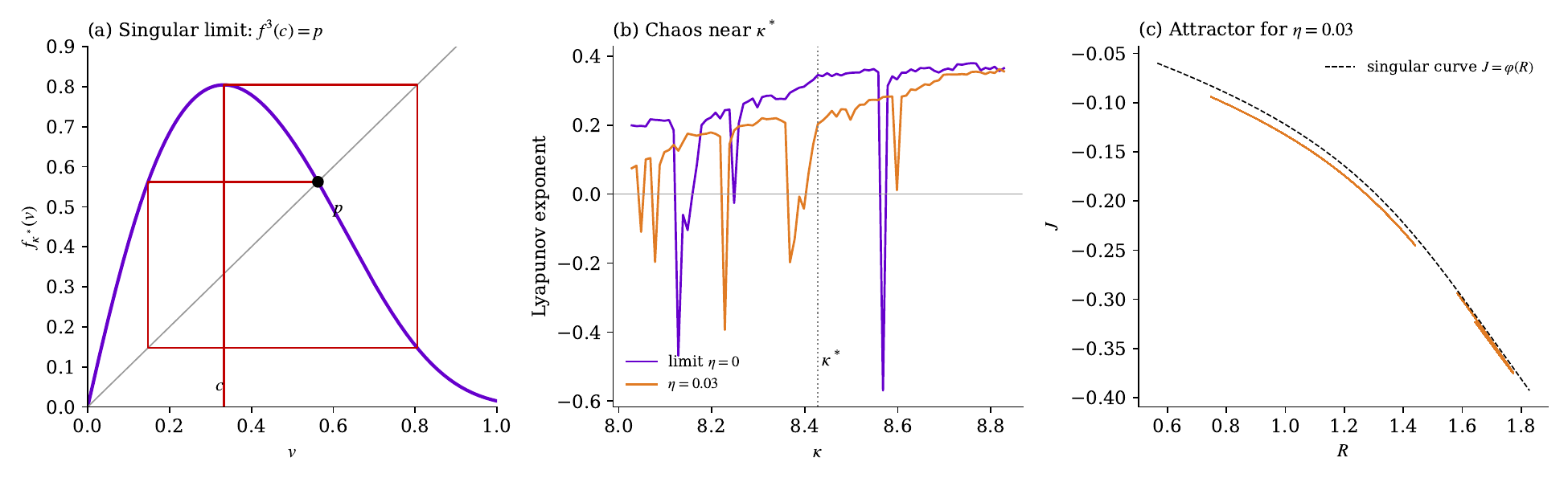}
\caption{Provably strange love. (a) The one-dimensional limit at the Misiurewicz parameter $\kappa^*$; the critical orbit lands on the repelling fixed point $p$ after three steps. (b) Lyapunov exponent against $\kappa$ in the limit $\eta=0$ and for $\eta=0.03$. (c) Attractor of $T_{\kappa^*,0.03}$ in the variables $(R,J)$, with the singular curve $J=-\tanh(\psi(R)/2)$, $\psi=\Gamma^{-1}$.}
\label{fig:rankone}
\end{figure}

The chaos of Proposition~\ref{prop:chaos} is numerical. Here we prove that strange attractors occur for a closely related couple. Juliet sets the schedule, $r(J)=\tau_0e^{-\kappa J}$, so the cooler she is the longer Romeo waits, and keeps only a fraction $\eta$ of her feeling from one date to the next; Romeo is eager, $R^+=\tilde R+\tanh(4\tilde R)$; and Juliet withdraws from his ardor, $J^+=\tilde J+\tanh(-\tilde R/2)$. The more Romeo loves, the more Juliet withdraws, the longer the separation and the more he forgets: this is the fold. As $\eta\to0$ the map reduces to $\hat f_\kappa(v)=(v+\tanh4v)\exp(-\lambda e^{\kappa\tanh(v/2)})$, $\lambda=\alpha\tau_0=0.1$, carrying Romeo's faded feeling from one date to the next (Figure~\ref{fig:rankone}a).

Strong relaxation combined with folding impulses makes the return map strongly dissipative with one expanding direction, the setting of the rank-one theory of Wang and Young \cite{wangyoung2001,wangyoung2008}, applied to periodically kicked oscillators in \cite{wangyoung2003}. It reduces strange attractors with SRB measures, for a positive-measure set of parameters, to conditions on a one-dimensional singular limit. We put the dating map in normal form (Lemma~\ref{rk:normal}), verify the conditions by interval arithmetic at a Misiurewicz parameter $\kappa^*\approx8.428186$, where the turning point lands on a repelling fixed point after three steps (Proposition~\ref{rk:cap}), and conclude (Theorem~\ref{rk:main}). The theorem is not effective, giving no bound on $\eta$ and no test of a given parameter; Section~\ref{rk:numerics} fills in that picture.

\subsection{The model}\label{rk:model}

Let $R(t)$ and $J(t)$ be the two feelings. Between encounters Romeo's feeling decays at the rate $\alpha>0$ and Juliet's does not change; at the encounter times $t_n$, which are determined below, the feelings jump. Writing $R^-=R(t_{n+1}^-)$ for Romeo's faded feeling just before the encounter and $J=J(t_n^+)$ for Juliet's feeling after the previous one,
\[
J(t_{n+1}^+)=\eta J+\tanh\bigl(-\tfrac12R^-\bigr),\qquad R(t_{n+1}^+)=\Gamma(R^-),\qquad \Gamma(v)=v+\tanh(4v),
\]
where $\eta\in[0,1)$ is the fraction of her feeling that Juliet retains from one encounter to the next. Juliet sets the schedule: $t_{n+1}-t_n=r\bigl(J(t_n^+)\bigr)$ with $r(J)=\tau_0e^{-\kappa J}$ and $\kappa>0$. Since $R^-=R(t_n^+)\exp(-\alpha r(J(t_n^+)))$, the map from one post-encounter state to the next is
\begin{equation}\label{rk:T}
T_{\kappa,\eta}(R,J)=\Bigl(\Gamma\bigl(R\,E_\kappa(J)\bigr),\ \eta J+\tanh\bigl(-\tfrac12R\,E_\kappa(J)\bigr)\Bigr),\qquad E_\kappa(J)=\exp\bigl(-\lambda e^{-\kappa J}\bigr),
\end{equation}
with $\lambda=\alpha\tau_0$, which we fix at $\lambda=0.1$. The continuous-time system is the suspension semiflow of $T_{\kappa,\eta}$ under the roof $r$, and since $r$ is bounded above and below on the invariant region used below, statements about $T_{\kappa,\eta}$ transfer to the flow. The factor $E_\kappa(J)$ is the fraction of Romeo's feeling that survives the separation, and $\eta$ plays the role of the dissipation parameter $b$ of \cite{wangyoung2001}.

\subsection{The rank-one framework}\label{rk:framework}

We recall the setting of \cite[Sect.~1.1 and Theorem~1.8]{wangyoung2001}; see also \cite{young2002}. Let $M=N\times[-1,1]$ with $N$ a closed interval or a circle, and consider a family $T_{a,b}:M\to M$ of the form
\[
T_{a,b}(x,y)=\bigl(F_a(x,y)+b\,u(x,y;a,b),\ b\,v(x,y;a,b)\bigr),\qquad a\in[a_0,a_1],\ b>0,
\]
with the following properties. (C1) $F$ is $C^4$ in $(x,y,a)$, and the $C^3$ norms of $u$ and $v$ in $(x,y,a)$ are bounded independently of $b$, which may replace a $C^4$ assumption on the whole family \cite[footnote~4]{wangyoung2001}; for $b>0$ each $T_{a,b}$ is a diffeomorphism onto its image, while $T_{a,0}$ maps $M$ into $N\times\{0\}$; and there are $K_1,K_2>0$ with $K_1^{-1}b\le|\det DT_{a,b}|\le K_2b$. The singular limit is $f_a(x)=F_a(x,0)$. (C2) There is $a^*$ such that $f=f_{a^*}$ is a Misiurewicz map in the sense of \cite{wangyoung2001}: its critical points are non-degenerate, it has negative Schwarzian derivative off the critical set, no periodic orbit is attracting or neutral, and the forward orbits of the critical points stay a positive distance away from the critical set. If $N$ is an interval, $f(N)$ lies in the interior of $N$. (C3) For every critical point $c$ of $f_{a^*}$, with $p=f_{a^*}(c)$ and $c(a)$, $p(a)$ their continuations, $\frac{d}{da}f_a(c(a))\ne\frac{d}{da}p(a)$ at $a=a^*$. (C4) For every critical point $c$, $\partial_yF_{a^*}(c,0)\neq0$.

\begin{theorem}[\cite{wangyoung2001}, Theorems~1.1, 1.3, 1.4 and~1.8]\label{rk:wy}
Under (C1)--(C4), there is $K>0$ such that for every sufficiently small $b>0$, $T_{a,b}$ maps $R=N\times[-Kb,Kb]$ strictly into its interior for $a$ near $a^*$, and there is a set of parameters $a$ of positive Lebesgue measure for which $T_{a,b}|_R$ has $q$ ergodic SRB measures, with $1\le q\le$ the number of critical points of $f_{a^*}$; Lebesgue-almost every point of $R$ is generic for one of them, and for each of them, after passing to a power of $T_{a,b}$ on a mixing component, Hölder observables satisfy the central limit theorem and have exponentially decaying correlations.
\end{theorem}

\subsection{Normal form}\label{rk:secnormal}

Let $\psi=\Gamma^{-1}$, which is a smooth increasing bijection of $\R$ because $\Gamma'\ge1$, and fix $s=0.01$ and $\varepsilon=10^{-50}$. Introduce the coordinates $x=\psi(R)$, which is Romeo's faded feeling just before the last encounter, and $y=(J+\tanh(x/2))/s$, so that $R=\Gamma(x)$ and $J=sy-\tanh(x/2)$.

\begin{lemma}[Normal form]\label{rk:normal}
In these coordinates
\[
T_{\kappa,\eta}=\bigl(F_\kappa,\ \eta\,v\bigr),\qquad F_\kappa(x,y)=\Gamma(x)\,E_\kappa\bigl(sy-\tanh(x/2)\bigr),\quad v(x,y)=y-\tanh(x/2)/s.
\]
For $\kappa\in[8,9]$ and $0<\eta\le1/101$ the following hold on $M=N\times[-1,1]$, $N=[\varepsilon,2]$.
(a) $F_\kappa$ and $v$ are $C^\infty$ in $(x,y,\kappa)$ and independent of $\eta$, so the regularity required in (C1) holds with $u\equiv0$.
(b) $T_{\kappa,\eta}(M)\subset(\varepsilon,0.86)\times[-101\eta,101\eta]\subset M$, and for $\eta<1/101$, $T_{\kappa,\eta}$ maps $N\times[-101\eta,101\eta]$ into its interior; in particular $f_\kappa(N)\subset\operatorname{int}N$.
(c) $T_{\kappa,\eta}$ is one-to-one on $M$.
(d) $\det DT_{\kappa,\eta}=\eta\,\Gamma'(x)\,E_\kappa(J)$, and its values on $M$ lie in $[\eta c_0,5\eta]$ with $c_0=\exp(-\lambda e^{9(\tanh1+s)})>0$.
(e) $\partial_yF_\kappa(x,y)>0$ for every $x>0$.
\end{lemma}
\begin{proof}
By \eqref{rk:T}, $x^+=\psi(R^+)=R\,E_\kappa(J)=\Gamma(x)E_\kappa(J)$ and $J^++\tanh(x^+/2)=\eta J$, hence $y^+=\eta J/s=\eta(y-\tanh(x/2)/s)$. Statement (a) is clear. For (b): Proposition~\ref{rk:cap}(vii) and (viii) give $\varepsilon<x^+\le0.8547$ on $M$, and $\tanh\in[0,1]$ gives $y^+\in\eta[-1-1/s,1]$; on $N\times[-101\eta,101\eta]$ this improves to $|y^+|\le\eta(101\eta+100)<101\eta$. For (c): $y^+$ determines $J$; then $\Gamma(x)=x^+/E_\kappa(J)$ determines $x$, and $y=(J+\tanh(x/2))/s$. For (d): with $E'=dE_\kappa/dJ$, $\partial_xF_\kappa=\Gamma'E_\kappa-\tfrac12\operatorname{sech}^2(x/2)\,\Gamma E'$, $\partial_yF_\kappa=s\,\Gamma E'$, $\partial_xv=-\operatorname{sech}^2(x/2)/(2s)$ and $\partial_yv=1$ give $\det DT=\eta\,\Gamma'E_\kappa$; moreover $1\le\Gamma'\le5$ and, since $J\ge-\tanh1-s$ on $M$, $c_0\le E_\kappa\le1$. Together with (c) this makes $T_{\kappa,\eta}$ a diffeomorphism onto its image. For (e): $\partial_yF_\kappa=s\,\Gamma(x)\,E_\kappa\,\lambda\kappa e^{-\kappa J}$.
\end{proof}

The constant $c_0\approx10^{-45}$ in (d) is extremely small because the bound is taken over all of $M$; (C1) asks only for bounds independent of $\eta$, which (d) provides. On the forward-invariant set $T_{\kappa,\eta}(M)$, where $x\le0.8547$ and therefore $J\ge-0.413$, the surviving fraction satisfies $E_\kappa(J)\ge0.016$, so the dynamics never visits the region where the bound is poor. The left end $\varepsilon$ of $N$ is needed only because $x=0$ is a (repelling) fixed point of the singular limit, while \cite{wangyoung2001} requires an interval that is mapped into its interior.

The singular limit is $f_\kappa(x)=F_\kappa(x,0)=\Gamma(x)\exp\bigl(-\lambda e^{\kappa\tanh(x/2)}\bigr)=\hat f_\kappa(x)$ on $N$: it sends Romeo's faded feeling at one encounter to his faded feeling at the next, in the limit in which Juliet arrives at every encounter without memory.

\subsection{Computer-assisted verification}\label{rk:seccap}

\begin{proposition}\label{rk:cap}
Let $K=[8.4281864640616,\,8.4281866640616]$. The following statements were established in $40$-digit interval arithmetic.
(i) For every $\kappa\in K$, $\hat f_\kappa$ has exactly one critical point $c_\kappa$ in $[0,3]$, contained in $[0.33265099,0.33265119]$; $\hat f_\kappa''<0$ on $[c_\kappa-0.05,c_\kappa+0.05]$; $\hat f_\kappa'>0$ on $[0,c_\kappa)$ and $\hat f_\kappa'<0$ on $(c_\kappa,3]$.
(ii) For every $\kappa\in K$, $\hat f_\kappa$ has a fixed point $p_\kappa\in[0.5625413,0.5625415]$ with $\hat f_\kappa'(p_\kappa)\in[-1.78024,-1.78023]$.
(iii) There is $\kappa^*\in K$ with $\hat f_{\kappa^*}^3(c)=p$. Along the critical orbit, $\hat f(c)\in[0.804871,0.804873]$ and $\hat f^2(c)\in[0.147537,0.147539]$, both at distance more than $0.05$ from $c$.
(iv) The Schwarzian derivative of $\hat f_\kappa$ is negative on $[0,2]\setminus\{c_\kappa\}$ for every $\kappa\in K$.
(v) On $K$, $\frac{d}{d\kappa}\bigl(\hat f_\kappa^3(c_\kappa)-p_\kappa\bigr)\in[-0.15982,-0.15980]$.
(vi) For every $\kappa\in K$, $\hat f_\kappa(v)>v$ for $v\in(0,p_\kappa)$.
(vii) For every $\kappa\in[8,9]$, $x\in[0,2]$ and $|y|\le1.01$, $F_\kappa(x,y)\le0.8547$.
(viii) For every $\kappa\in[8,9]$ and $|y|\le1$, $F_\kappa(x,y)\ge2.6\times10^{-45}$ for $x\in[0.01,2]$ and $F_\kappa(x,y)\ge4.4\,x$ for $x\in(0,0.01]$; hence $F_\kappa(x,y)>\varepsilon$ on $M$.
\end{proposition}
\begin{proof}
The accompanying script \texttt{Strange\_Love\_checks.py} (Python~3.12) uses \texttt{mpmath.iv} 1.3.0 at 40 decimal digits and records its enclosures in \texttt{verification.json}. Decimal endpoints enter as strings or rational numbers. We evaluate derivatives by the product and chain rules with $\tanh u=1-2/(e^{2u}+1)$. For (i) we bound the sign of the first derivative outside $[0.2826,0.3827]$ and prove strict concavity inside. Adaptive rational bisection accepts a box only when the interval inequality holds throughout it. The Schwarzian, growth, upper and lower tests took 84, 8, 185 and 6 accepted boxes respectively. The last two use monotonicity in $y$. Two sign-preserving bisections tighten each root bracket over $K$ and separately at each endpoint. In (iv) we used the quantity $2\hat f'\hat f'''-3(\hat f'')^2$, which has the sign of the Schwarzian derivative wherever $\hat f'\ne0$, divided by the positive factor $\exp(-2\lambda e^{\kappa\tanh(v/2)})$ to keep the enclosures well scaled near $v=2$; it is negative on all of $[0,2]$. The second part of (viii) follows from $\Gamma(x)\ge x\,(5-64x^2/3)$ and $E_\kappa(J)\ge E_9(-\tanh(0.005)-s)$, whose product was enclosed. In (vi), the inequality on $[10^{-3},c]$ was checked directly; on $(0,10^{-3}]$ it follows from $\hat f(v)/v\ge(1+3.99)\exp(-\lambda e^{\kappa\tanh(5\cdot10^{-4})})>4.5$, using $\tanh(4v)\ge4v-(4v)^3/3$; and on $[c,p)$ it follows because $\hat f(v)-v$ is decreasing there and positive at the left end of the enclosure of $p$. The enclosures of $c_\kappa$ and $p_\kappa$ follow from sign changes of $\hat f'$ and of $\hat f(v)-v$ at the ends of the enclosing intervals together with the monotonicity in (i) and $\hat f'<-1$ on the enclosure of $p$. For (iii), $\hat f^3(c)-p$ was enclosed at both ends of $K$, giving $[1.5967\times10^{-8},1.5996\times10^{-8}]$ at the left end and $[-1.5996\times10^{-8},-1.5967\times10^{-8}]$ at the right end; since $c_\kappa$ and $p_\kappa$ depend continuously on $\kappa$, the intermediate value theorem gives $\kappa^*$. For (v), the derivative was expanded by the chain rule using $\hat f'(c)=0$ and $dp/d\kappa=\partial_\kappa\hat f(p)/(1-\hat f'(p))$ and enclosed over $K$.
\end{proof}

\begin{corollary}\label{rk:mis}
The singular limit $f_{\kappa^*}=\hat f_{\kappa^*}$ on $N=[\varepsilon,2]$ satisfies (C2) and (C3), and the family satisfies (C4).
\end{corollary}
\begin{proof}
Write $\hat f=\hat f_{\kappa^*}$. By (i) there is one critical point, and it is non-degenerate; by (iv) the Schwarzian derivative is negative on $N\setminus\{c\}$; and $\hat f(N)\subset\operatorname{int}N$ by Lemma~\ref{rk:normal}(b). Every orbit in $N$ enters the core $I=[\hat f^2(c),\hat f(c)]$, which is invariant: points of $[\varepsilon,\hat f^2(c))$ increase by (vi) and $\hat f$ is increasing there, and $\hat f$ maps $(\hat f(c),2]$ into $(0,\hat f^2(c))$ because it is decreasing on $[c,2]$. Hence every periodic orbit in $N$ lies in $I$, where $\hat f$ is $S$-unimodal. By Singer's theorem \cite{singer1978} an attracting or neutral periodic orbit in $I$ would attract $c$ or a boundary point of $I$; both boundary points lie on the critical orbit, which lands on the repelling fixed point $p$ by (ii) and (iii). There are therefore no attracting or neutral periodic orbits, and by (iii) the critical orbit stays at distance more than $0.05$ from $c$. This is (C2). Such maps are uniformly expanding away from neighborhoods of $c$ by the theorems of Misiurewicz and Mañé \cite{misiurewicz1981,mane1985,demelovanstrien1993}, and they belong to the class of maps treated in \cite{wangyoung2006,wangyoung2008}.

For (C3), let $x_1=\hat f(c)$ and let $x_1(\kappa)$ be the continuation of $x_1$ defined by $\hat f_\kappa^2(x_1(\kappa))=p_\kappa$ on the branch through $x_1$, which exists because $(\hat f^2)'(x_1)=\hat f'(x_1)\hat f'(\hat f(x_1))\neq0$, both points lying outside $[c-0.05,c+0.05]$. Differentiating $\hat f_\kappa^2(x_1(\kappa))=p_\kappa$ and $g(\kappa)=\hat f_\kappa^2(\hat f_\kappa(c_\kappa))-p_\kappa$ gives
\[
g'(\kappa^*)=(\hat f^2)'(x_1)\Bigl(\tfrac{d}{d\kappa}\hat f_\kappa(c_\kappa)-\tfrac{d}{d\kappa}x_1(\kappa)\Bigr),
\]
and $g'(\kappa^*)\ne0$ by (v). This is (C3). Condition (C4) is Lemma~\ref{rk:normal}(e), since $c>0$.
\end{proof}

\subsection{Main result}\label{rk:secmain}

\begin{theorem}[Strange Love Theorem]\label{rk:main}
There is $\eta_0>0$ such that for every $\eta\in(0,\eta_0)$ there is a set $\Delta_\eta\subset[8,9]$ of positive Lebesgue measure such that for $\kappa\in\Delta_\eta$ the return map $T_{\kappa,\eta}$ on $M$ has a unique SRB measure $\mu$. The measure $\mu$ is physical, its generic points have full Lebesgue measure in $M$, it has a positive Lyapunov exponent, and, after passing to a power of $T_{\kappa,\eta}$ on a mixing component, Hölder observables satisfy the central limit theorem and have exponentially decaying correlations. For the impulsive system, continuous-time averages along Lebesgue-almost every trajectory starting in $M$ exist and are given by the suspension of $\mu$ under the roof $r$.
\end{theorem}
\begin{proof}
By Lemma~\ref{rk:normal} and Corollary~\ref{rk:mis}, the family $T_{\kappa,\eta}$, with $a=\kappa\in[8,9]$ and $b=\eta$, satisfies (C1)--(C4). Theorem~\ref{rk:wy} gives the statement for the return map on $R=N\times[-101\eta,101\eta]$ with $q=1$, since $f_{\kappa^*}$ has one critical point; the Lyapunov exponent is positive by the definition of an SRB measure. Since $T_{\kappa,\eta}(M)\subset R$ by Lemma~\ref{rk:normal}(b) and $T_{\kappa,\eta}$ is a diffeomorphism onto its image, the preimage of a Lebesgue-null subset of $R$ is Lebesgue-null in $M$, so Lebesgue-almost every point of $M$ is generic as well. For any continuous observable $H$ on the suspension, $A(x)=\int_0^{r(x)} H(x,t)\,dt$ is continuous. At a generic base point the ratio of the sums of $A$ and $r$ tends to $\int A\,d\mu/\int r\,d\mu$. Bounded roofs make the initial and final partial intervals negligible.
\end{proof}

\begin{remark}
Conditions (C1)--(C4) correspond to the hypotheses of \cite{wangyoung2001} as follows. (C2) is the definition of a Misiurewicz map in Step~I of Section~1.1 there, together with the requirement $f(I)\subset\operatorname{int}I$ of the theorem on interval maps (Theorem~1.8). (C3) is the transversality condition of Step~II. The embedding requirements in (C1) are Steps~III and~IV, including $T_{a,0}(M)\subset N\times\{0\}$, which holds for our family because the second component of $T_{\kappa,\eta}$ is $\eta v$; the regularity requirement is the form of $T_{a,b}$ at the end of Section~1.1 there, which our family satisfies with $u\equiv0$ and with $F_\kappa$ and $v$ smooth and independent of $\eta$. (C4) is the non-degeneracy condition of Step~IV. The determinant bound in (C1) is condition (**) of Section~1.2 there, under which Theorem~1.3 bounds the number of ergodic SRB measures by the number of critical points and makes Lebesgue-almost every point of $R$ generic. The invariance of $R=N\times[-Kb,Kb]$ in Theorem~1.8 there is Lemma~\ref{rk:normal}(b) with $K=101$.
\end{remark}

\begin{corollary}[Fading between encounters]\label{rk:fading}
Suppose that Juliet's feeling also decays toward zero between dates at rate $\beta$, so that her retained term $\eta J$ becomes $\eta Je^{-\beta r(J)}$. For each fixed $\beta$ with $0\le\beta\tau_0\le10^{-4}$, the conclusions of Theorem~\ref{rk:main} hold for the resulting map; the threshold $\eta_0$ and the sets $\Delta_\eta$ may depend on $\beta$.
\end{corollary}
\begin{proof}
Write $D(J)=J e^{-\beta r(J)}$. In the same coordinates the first component stays $F_\kappa$ and the second becomes $\eta D(J)/s$. Thus the singular limit, its critical orbit and the conditions (C2)--(C4) are unchanged. The bounds on $x^+$ in Lemma~\ref{rk:normal}(b) involve only the first component, and since $|D(J)|\le|J|$ the bound on $y^+$ still holds. On $M$, $|J|<0.78$ and
\[
D'(J)=e^{-\beta r(J)}(1+\beta\kappa J r(J)),\qquad
|\beta\kappa J r(J)|\le 10^{-4}(9)(0.78)e^{9(0.78)}<0.79.
\]
Since also $\beta r(J)\le10^{-4}e^{9(0.78)}<0.12$, we have $D'\ge0.21\,e^{-0.12}>0.18$ on $M$. Hence $D$ is strictly increasing there, so the second coordinate determines $J$ and the first then determines $x$. The function $D$ is smooth, so the second component divided by $\eta$ has $C^3$ norms independent of $\eta$, and the determinant is $\eta\Gamma'(x)E_\kappa(J)D'(J)$, which lies between fixed positive multiples of $\eta$; this gives (C1). The remaining conditions are identical to those of Theorem~\ref{rk:main}.
\end{proof}
The bound on $\beta\tau_0$ comes only from the injectivity estimate in this proof (the argument allows $\beta\tau_0$ up to about $1.4\times10^{-4}$), not from the dynamics. The extension retains unilateral scheduling and the small retention factor, and leaves the joint-scheduling conjecture open.

\subsection{Numerical illustration}\label{rk:numerics}

Figure~\ref{fig:rankone} shows the singular limit at $\kappa^*$ with its critical orbit, the Lyapunov exponent of the return map near $\kappa^*$, and an attractor. On a grid of $81$ values of $\kappa$ in $[\kappa^*-0.4,\kappa^*+0.4]$ the largest Lyapunov exponent exceeds $0.02$ for $93\%$, $94\%$, $90\%$ and $74\%$ of the grid for $\eta=0$, $0.01$, $0.03$ and $0.05$. At $\kappa^*$ the exponent is $0.345$ in the singular limit and $0.338, 0.327, 0.307, 0.276, 0.204$ for $\eta=10^{-4},10^{-3},3\times10^{-3},10^{-2},3\times10^{-2}$; for $\eta=10^{-4}$ the empirical distribution of Romeo's feeling differs from the invariant density of the singular limit by $0.024$ in $L^1$, below the sampling noise $0.040$ between two halves of one run. Under independent random perturbations of $\lambda$, of the coefficient $4$ in $\Gamma$ and of the coefficient $1/2$ in Juliet's response by up to $5\%$, the fraction of $\kappa\in[7.5,9.5]$ with positive exponent has median $79\%$ and minimum $61\%$ for the singular limit, and median $77\%$ and minimum $56\%$ for $\eta=0.01$, over $30$ perturbations. The Jacobian determinant computed by finite differences agrees with Lemma~\ref{rk:normal}(d) to six digits.

\subsection{Discussion}

Two ingredients made a rank-one analysis possible: forgetting of one variable at each impulse, which supplies strong dissipation, and dependence of the impulse time on that variable, which supplies the fold. In kicked oscillators \cite{wangyoung2003} the kicks arrive at fixed times and the fold comes from shear between kicks; here the kick times are set by the state, the fold comes from the schedule itself, and Lemma~\ref{rk:normal} brings this situation into normal form. Without the first ingredient, as in the Romeo and Juliet archetype, where both partners fade at comparable rates, we found no one-dimensional limit, and Conjecture~\ref{conj:rj} remains open. In plain words, a Juliet who sets the schedule and starts each date nearly afresh makes Romeo provably chaotic for a positive measure of her sensitivities $\kappa$. Which roofs, combined with which jumps, produce rank-one dynamics in general is an open question.

\section{Secret date nights and the thermodynamics of drama}\label{sec:thermo}

A varying roof can still hide a fixed schedule.

\begin{theorem}[Secret Date Night Theorem]\label{thm:secret}
Suppose that $r=r_*+h\circ F-h$ almost everywhere, for a constant $r_*>0$ and a measurable function $h$. Then $g(x,s)=\exp\bigl(2\pi i(s+h(x))/r_*\bigr)$ is an eigenfunction of the love flow with eigenvalue $1/r_*$, so the flow is not weakly mixing.
\end{theorem}
\begin{proof}
Between encounters $g$ rotates at the rate $2\pi/r_*$. At the jump $(x,r(x))\mapsto(F(x),0)$ the phase changes from $(r(x)+h(x))/r_*=1+h(F(x))/r_*$ to $h(F(x))/r_*$, which leaves $g$ unchanged.
\end{proof}

Here $h$ is a lateness: a couple whose dates are late by $h$ relative to a fixed calendar, with the following interval shortened accordingly, is on a date night in disguise. For hyperbolic base dynamics, Dolgopyat's theory gives exponential decay of correlations when the roof is far from cohomologous to a locally constant function \cite{dolgopyat1998}, but the dating map is not known to be hyperbolic. Whether the feeling-driven Romeo and Juliet flow is mixing is open: over $3\times10^5$ time units the autocorrelation of $R(t)$ falls to $0.31$ at lags $2$--$5$ and below $0.09$ at lags $5$--$20$, but a residual of up to $0.16$ persists to lag $60$ and is reproduced to within $0.008$ by each half of the trajectory. Finite-time autocorrelations cannot decide weak mixing.

\begin{conjecture}
For the Romeo and Juliet parameters of Proposition~\ref{prop:chaos} at $\kappa=1.5$, there exists an ergodic physical measure $\mu\ne\delta_0$ with positive largest exponent such that the suspension is weakly mixing with respect to $\mu^r$. In particular the roof is not measurably cohomologous to a constant for this $\mu$.
\end{conjecture}
The measure matters. The origin is fixed, and its point mass suspends to a periodic orbit. Excluding constant cohomology alone would still leave other possible eigenfrequencies.

Thermodynamic formalism asks which relationship is the most dramatic. For a continuous potential $\phi$ the topological pressure is $P_F(\phi)=\sup_\mu\bigl(h_\mu(F)+\int\phi\,d\mu\bigr)$ over invariant probability measures \cite{walters1982}. A maximizing measure, when one exists, is an equilibrium state. Upper semicontinuity of the entropy map suffices for existence on a compact base. We do not assume it here.

\begin{theorem}[Variational Principle of Drama]\label{thm:dramavp}
Consider $F$ on the compact forward-invariant box $B$ of Lemma~\ref{lem:box}, which carries every invariant probability measure, and suppose $h_{\mathrm{top}}(F)<\infty$ and $r\ge r_{\min}>0$. Then $s\mapsto P_F(-sr)$ is continuous and strictly decreasing, with a unique zero $s^*\ge0$, and every invariant measure satisfies
\[
\frac{h_\mu(F)}{\int r\,d\mu}\le s^*,
\]
with equality exactly for the equilibrium states of $-s^*r$.
\end{theorem}
\begin{proof}
For any $\mu$, $h_\mu(F)-s\int r\,d\mu$ is affine and decreasing in $s$ with slope at most $-r_{\min}$, so the supremum $P_F(-sr)$ is convex, continuous and strictly decreasing, equals $h_{\mathrm{top}}(F)\ge0$ at $s=0$, and tends to $-\infty$. At $s^*$ the definition of pressure gives $h_\mu(F)-s^*\int r\,d\mu\le0$ for every $\mu$, with equality exactly for equilibrium states.
\end{proof}

By Abramov's formula $s^*$ is the supremum of entropy rates per unit time, and for hyperbolic base dynamics it is the topological entropy of the flow \cite{bowenruelle1975,parrypollicott1990}; $s^*$ is an inverse temperature and the roof an energy. For a separate symbolic example, suppose every date is good or bad, any sequence can occur, and the couple waits one unit after a good date and two after a bad one. Then $F$ is the full two-shift, $P(-sr)=\log(e^{-s}+e^{-2s})$, and the equilibrium state of $-sr$ is Bernoulli with probabilities $e^{-s}$ and $e^{-2s}$.

\begin{corollary}[The Golden Ratio of Romance]
In this dating model the largest possible drama per unit time is $s^*=\log\varphi$, where $\varphi=(1+\sqrt5)/2$, and it is attained only by the relationship in which each date is good with probability $1/\varphi\approx0.618$, independently of the others.
\end{corollary}
\begin{proof}
$e^{-s}+e^{-2s}=1$ is the equation $u^2+u-1=0$ for $u=e^{-s}$, whose positive root is $1/\varphi$. By Theorem~\ref{thm:dramavp} the measures attaining $s^*$ are the equilibrium states of $-s^*r$. Since $r$ depends only on the first symbol, $-s^*r$ is locally constant, and on the full shift such a potential has a unique equilibrium state \cite{bowen1975,walters1982}, the Bernoulli measure with probabilities $e^{-s^*}=1/\varphi$ and $e^{-2s^*}=1/\varphi^2$.
\end{proof}

Numerically, maximizing $h(p)/(p+2(1-p))$ over Bernoulli measures gives $p=0.6180339885$ and $0.48121182506=\log\varphi$, and $2\times10^4$ random two-state Markov measures never exceed it (Figure~\ref{fig:optdrama}b). With waits $r_1,\dots,r_n$, $s^*$ solves $\sum_ie^{-s r_i}=1$ and the optimal frequencies are $e^{-s^*r_i}$; for waits $0.5,1,2,4$ they are $0.566$, $0.321$, $0.103$ and $0.011$, about one disastrous date in a hundred. The golden ratio therefore comes from the chosen waiting times and from the free choice of symbolic sequences; it has no universal interpretation as a frequency in observed relationships. For the Romeo and Juliet map, a horseshoe would make Theorem~\ref{thm:dramavp} a rigorous lower bound for its drama rate.

\section{Optimal dating}\label{sec:optimal}

When should a couple meet? Suppose each encounter costs $\gamma>0$, in money, effort or courage, and the couple values the flow of well-being $U(x)=\tanh R+\tanh J$, which saturates because no feeling is worth unlimited cost. For a schedule given by a feedback roof $r(x)$, the long-run welfare is
\[
W=\avg{U}-\gamma\,\nu,
\]
where $\nu$ is the number of encounters per unit time. Choosing encounter times freely is an ergodic impulse-control problem \cite{bensoussanlions1984}: the optimal average welfare $\varrho$ and a relative value function $u$ satisfy the quasi-variational inequality
\[
\max\Bigl\{-\Lambda(x-m)\cdot\nabla u(x)+U(x)-\varrho,\ \ u\bigl(G(x)\bigr)-u(x)-\gamma\Bigr\}=0,
\]
and the couple meets exactly when the second term vanishes, that is, when the value of a kick pays for its cost.

\begin{proposition}[Optimal Date Night]\label{prop:optdate}
Restrict to constant schedules $r\in[r_0,\infty)$, and suppose that for each such $r$ the dating map $F_r$ has a unique globally attracting fixed point $x^*(r)$ depending continuously on $r$. Then $W(r)=r^{-1}\int_0^rU(\Phi_s(x^*(r)))\,ds-\gamma/r$ is continuous and tends to $W_\infty=\tanh R_\infty+\tanh J_\infty$ as $r\to\infty$. Consequently, if $W(r_1)>W_\infty$ for some $r_1$, there is an optimal interval $r^*<\infty$; if $W(r)<W_\infty$ for every $r$, the supremum is approached only by never meeting.
\end{proposition}
\begin{proof}
Continuity follows from that of $x^*$ and of the integrand. The fixed points lie in the bounded box of Lemma~\ref{lem:box}, so $U(\Phi_s(x^*(r)))\to U(m)$ as $s\to\infty$ uniformly in $r$, and the time average over $[0,r]$ converges to $U(m)=W_\infty$, while $\gamma/r\to0$.
\end{proof}

\begin{figure}[t]
\centering
\includegraphics[width=\textwidth]{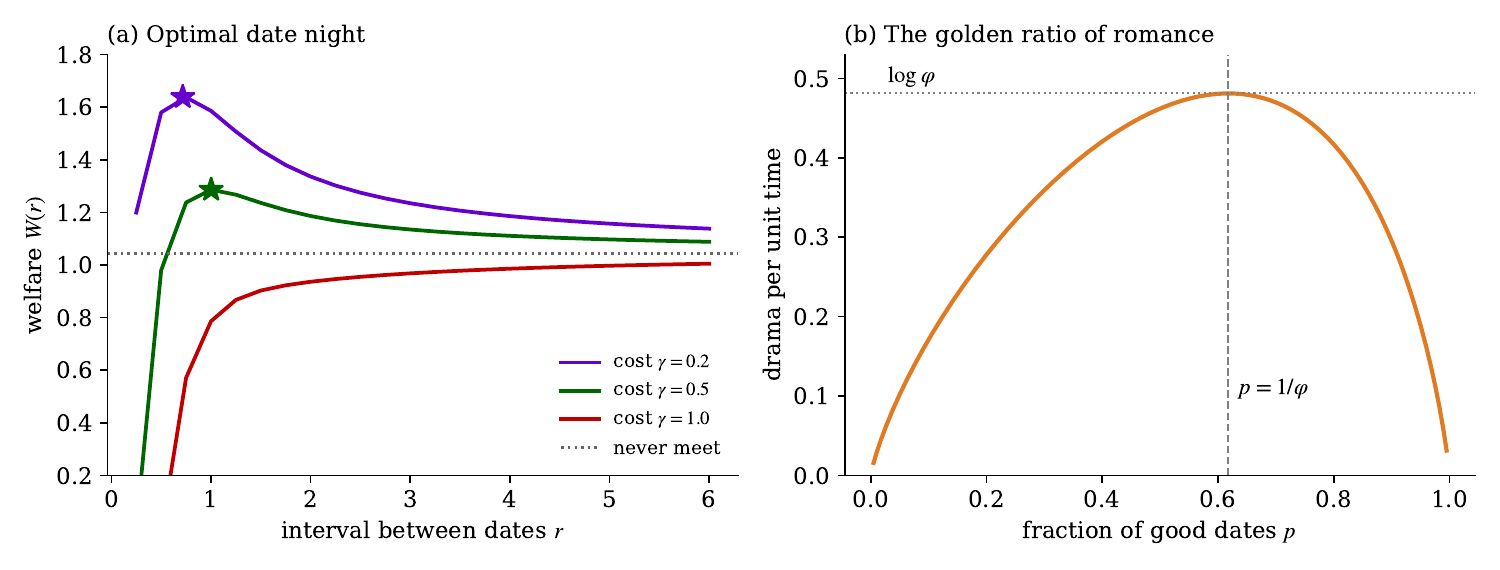}
\caption{(a) Long-run welfare against the interval between dates for three costs per date; stars mark the optimal intervals and the dotted line the welfare of never meeting. (b) Drama per unit time against the fraction of good dates when bad dates are followed by twice as long a wait; the maximum is $\log\varphi$ at $p=1/\varphi$.}
\label{fig:optdrama}
\end{figure}

For the Cowherd and Weaver Girl with a free schedule, the hypothesis was checked on $r\in[0.25,6]$ (orbits from two distant states agree to $4\times10^{-16}$). With $\gamma=0.2$ the optimal interval is $r^*=0.716$, $W=1.639$, against $W_\infty=1.044$; with $\gamma=0.5$, $r^*=1.002$ and $W=1.286$. With $\gamma=1$ no schedule beats never meeting: if dates are expensive enough, it is better, like Majnun, to love the image (Figure~\ref{fig:optdrama}a).

The inequality suggests a feedback rule: meet when you miss each other, that is, when $\tilde R+\tilde J$ falls to a threshold $\theta$. The best threshold gives $W=1.6384$ ($\gamma=0.2$) and $1.2861$ ($\gamma=0.5$), within $0.03\%$ of the best constant schedule, settling into periods $0.737$ and $0.983$: the couple who meets when they miss each other finds the optimal date night by themselves. For $20$ couples with all parameters perturbed by up to $10\%$ and $\gamma=0.2$, an optimal interval always exists, and the best threshold rule is between $0.004\%$ below and $0.15\%$ above the best constant schedule.

\section{Numerical methods and verification}\label{sec:numerics}

All computations iterate the explicit dating map, with the flow evaluated exactly between encounters by \eqref{eq:fade}, so there is no time discretization. Lyapunov exponents were computed by two-trajectory renormalization \cite{benettin1980} (separation $10^{-9}$, $2\times10^3$ transient and $2\times10^4$ averaging iterates); time averages both from \eqref{eq:kac} with $2\times10^5$ encounters and by exact integration of an independent trajectory; autocorrelations from $R(t)$ sampled at spacing $0.05$ over $2\times10^4$ time units; the friend-zone manifold by inverse iteration with Newton's method; and welfare integrals by adaptive quadrature. Robustness tests draw each parameter uniformly within $\pm10\%$ ($\pm5\%$ for the rank-one family).

\paragraph{Independent tangent calculation.}
For Proposition~\ref{prop:chaos}, we also propagated a unit tangent vector using
\[
DF(x)=DG(\Phi_r(x))\bigl[e^{-\Lambda r}-\Lambda(\Phi_r(x)-m)\nabla r(x)^{\mathsf T}\bigr].
\]
We set the roof derivative to zero on clipped branches, using that convention at equality. Starting at $(0.1,0.2),(1,-0.5),(-0.3,0.8)$ with tangent $(1,0)$, we normalized after each step, discarded 2,000 steps and recorded estimates at 20,000 and 100,000 returns. At the longer horizon the ranges across starts were $[0.1455,0.1460]$, $[0.1708,0.1742]$ and $[0.0519,0.0529]$ for $\kappa=1,1.5,2$, respectively (rounded outwards). At the same horizon, for $\kappa=0$ and $0.5$, all magnitudes were below $0.00035$. These ranges describe finite samples. In the triangle, nearby trajectories can exchange the order of events. Its two-trajectory estimates may include this effect and lack an independent tangent check.

\section{Outlook: love in space}

The roof has a spatial reading, as the time it takes to travel to each other. Let $\rho_R(x,t)$ and $\rho_J(x,t)$ be the lovers' densities in physical or social space, each moving along the gradient of the other's density according to the sign of the current feeling,
\[
\partial_t\rho_R=D_R\Delta\rho_R-\nabla\cdot\bigl(\chi_R(R)\rho_R\nabla\rho_J\bigr),\qquad
\partial_t\rho_J=D_J\Delta\rho_J-\nabla\cdot\bigl(\chi_J(J)\rho_J\nabla\rho_R\bigr),
\]
with $\chi_R(R)$ of the sign of $R$, while feelings change at a rate proportional to the overlap $\int\rho_R\rho_J\,dx$. For a pursuit-and-withdrawal coupling this is a pursuit–evasion system in which pursuer and evader swap roles as the feelings change sign, a feedback absent from the predator–prey taxis literature \cite{tsyganov2004,kellersegel1971}. A community version, with mean feelings diffusing through a population and jealousy as a faster-diffusing inhibitor, would support Turing patterns of love and hostility. Our suspension semiflow is the single-couple, well-mixed limit of both.

\section{Limitations, or why your partner is not a dynamical system}

Love is not a pair of real numbers, and real parameters change with time, circumstance and the number of mathematicians in the household. Our kicks are deterministic, and a stochastic dating map is the natural next step. Families act in more ways than an additive bias, and Section~\ref{sec:marriage} relies on a cooperative coupling. The archetypes isolate one mechanism each (who controls the roof, and what feelings relax toward) and describe no population; readers from the traditions concerned will know many stories that fit a different archetype. The chaos of Proposition~\ref{prop:chaos} is numerical, with an unexplained dependence on the shape of the roof; the attractors of Section~\ref{sec:rankone} are proved for a modified couple, through a non-effective theorem and a computer-assisted verification of its hypotheses. Finally, the parameters are constructed, not calibrated: the headline numerical claims survive $10\%$ perturbations, but none has been estimated from data.

\section*{Code availability}
All code associated with this study is available upon request.


\begin{thebibliography}{99}\small
\bibitem{bensoussanlions1984} A.~Bensoussan, J.-L. Lions, \emph{Impulse Control and Quasi-Variational Inequalities}, Gauthier-Villars, Paris, 1984.
\bibitem{bainovsimeonov1993} D.~Bainov, P.~Simeonov, \emph{Impulsive Differential Equations: Periodic Solutions and Applications}, Longman, Harlow, 1993.
\bibitem{dolgopyat1998} D.~Dolgopyat, On decay of correlations in Anosov flows, \emph{Ann. of Math.} 147 (1998) 357--390.
\bibitem{tucker2011} W.~Tucker, \emph{Validated Numerics: A Short Introduction to Rigorous Computations}, Princeton University Press, Princeton, 2011.
\bibitem{singer1978} D.~Singer, Stable orbits and bifurcation of maps of the interval, \emph{SIAM J. Appl. Math.} 35 (1978) 260--267.
\bibitem{dante} Dante Alighieri, \emph{Vita Nuova} (c.~1294); English translation by M.~Musa, Oxford University Press, Oxford, 1992.
\bibitem{kellersegel1971} E.~F. Keller, L.~A. Segel, Model for chemotaxis, \emph{J. Theor. Biol.} 30 (1971) 225--234.
\bibitem{benettin1980} G.~Benettin, L.~Galgani, A.~Giorgilli, J.-M. Strelcyn, Lyapunov characteristic exponents for smooth dynamical systems and for Hamiltonian systems; a method for computing all of them, \emph{Meccanica} 15 (1980) 9--20.
\bibitem{smith1986} H.~L. Smith, Periodic competitive differential equations and the discrete dynamics of competitive maps, \emph{J. Differential Equations} 64 (1986) 165--194.
\bibitem{homer} Homer, \emph{The Odyssey}; English translation by E.~Wilson, W.~W. Norton, New York, 2018.
\bibitem{cfs1982} I.~P. Cornfeld, S.~V. Fomin, Ya.~G. Sinai, \emph{Ergodic Theory}, Springer, New York, 1982.
\bibitem{sprott2004} J.~C. Sprott, Dynamical models of love, \emph{Nonlinear Dynamics Psychol. Life Sci.} 8 (2004) 303--314.
\bibitem{gottman2002} J.~M. Gottman, J.~D. Murray, C.~C. Swanson, R.~Tyson, K.~R. Swanson, \emph{The Mathematics of Marriage: Dynamic Nonlinear Models}, MIT Press, Cambridge, MA, 2002.
\bibitem{keener1981} J.~P. Keener, F.~C. Hoppensteadt, J.~Rinzel, Integrate-and-fire models of nerve membrane response to oscillatory input, \emph{SIAM J. Appl. Math.} 41 (1981) 503--517.
\bibitem{wauer2007} J.~Wauer, D.~Schwarzer, G.~Q. Cai, Y.~K. Lin, Dynamical models of love with time-varying fluctuations, \emph{Appl. Math. Comput.} 188 (2007) 1535--1548.
\bibitem{barleycherif2011} K.~Barley, A.~Cherif, Stochastic nonlinear dynamics of interpersonal and romantic relationships, \emph{Appl. Math. Comput.} 217 (2011) 6273--6281.
\bibitem{young2002} L.-S. Young, What are SRB measures, and which dynamical systems have them?, \emph{J. Stat. Phys.} 108 (2002) 733--754.
\bibitem{abramov1959} L.~M. Abramov, On the entropy of a flow, \emph{Dokl. Akad. Nauk SSSR} 128 (1959) 873--875.
\bibitem{tsyganov2004} M.~A. Tsyganov, J.~Brindley, A.~V. Holden, V.~N. Biktashev, Soliton-like phenomena in one-dimensional cross-diffusion systems: a predator--prey pursuit and evasion example, \emph{Physica D} 197 (2004) 18--33.
\bibitem{misiurewicz1981} M.~Misiurewicz, Absolutely continuous measures for certain maps of an interval, \emph{Publ. Math. IHES} 53 (1981) 17--51.
\bibitem{hirschsmith2005} M.~W. Hirsch, H.~L. Smith, Monotone dynamical systems, in \emph{Handbook of Differential Equations: Ordinary Differential Equations}, vol.~2, Elsevier, Amsterdam, 2005, 239--357.
\bibitem{bielczyk2012} N.~Bielczyk, M.~Bodnar, U.~Fory\'s, Delay can stabilize: love affairs dynamics, \emph{Appl. Math. Comput.} 219 (2012) 3923--3937.
\bibitem{nizamikhosrow} Nizami Ganjavi, \emph{Khosrow and Shirin} (c.~1180); abridged English prose version in P.~J. Chelkowski, \emph{Mirror of the Invisible World: Tales from the Khamseh of Nizami}, Metropolitan Museum of Art, New York, 1975, 21--48.
\bibitem{nizami} Nizami Ganjavi, \emph{Layla and Majnun} (1188); English translation by R.~Gelpke, \emph{The Story of Layla and Majnun}, Omega Publications, New Lebanon, NY, 1997.
\bibitem{regan2012} P.~C. Regan, S.~Lakhanpal, C.~Anguiano, Relationship outcomes in Indian-American love-based and arranged marriages, \emph{Psychol. Rep.} 110 (2012) 915--924.
\bibitem{demottoni1981} P.~de Mottoni, A.~Schiaffino, Competition systems with periodic coefficients: a geometric approach, \emph{J. Math. Biol.} 11 (1981) 319--335.
\bibitem{bowen1975} R.~Bowen, \emph{Equilibrium States and the Ergodic Theory of Anosov Diffeomorphisms}, Lecture Notes in Math.\ 470, Springer, Berlin, 1975.
\bibitem{walters1982} P.~Walters, \emph{An Introduction to Ergodic Theory}, Springer, New York, 1982.
\bibitem{wangyoung2006} Q.~Wang, L.-S. Young, Nonuniformly expanding 1D maps, \emph{Comm. Math. Phys.} 264 (2006) 255--282.
\bibitem{wangyoung2003} Q.~Wang, L.-S. Young, Strange attractors in periodically-kicked limit cycles and Hopf bifurcations, \emph{Comm. Math. Phys.} 240 (2003) 509--529.
\bibitem{wangyoung2001} Q.~Wang, L.-S. Young, Strange attractors with one direction of instability, \emph{Comm. Math. Phys.} 218 (2001) 1--97.
\bibitem{wangyoung2008} Q.~Wang, L.-S. Young, Toward a theory of rank one attractors, \emph{Ann. of Math.} 167 (2008) 349--480.
\bibitem{bowenruelle1975} R.~Bowen, D.~Ruelle, The ergodic theory of Axiom A flows, \emph{Invent. Math.} 29 (1975) 181--202.
\bibitem{mirollostrogatz1990} R.~E. Mirollo, S.~H. Strogatz, Synchronization of pulse-coupled biological oscillators, \emph{SIAM J. Appl. Math.} 50 (1990) 1645--1662.
\bibitem{goebel2012} R.~Goebel, R.~G. Sanfelice, A.~R. Teel, \emph{Hybrid Dynamical Systems: Modeling, Stability, and Robustness}, Princeton University Press, Princeton, 2012.
\bibitem{mane1985} R.~Ma\~n\'e, Hyperbolicity, sinks and measure in one dimensional dynamics, \emph{Comm. Math. Phys.} 100 (1985) 495--524.
\bibitem{coombesbressloff1999} S.~Coombes, P.~C. Bressloff, Mode locking and Arnold tongues in integrate-and-fire oscillators, \emph{Phys. Rev. E} 60 (1999) 2086--2096.
\bibitem{strogatzbook} S.~H. Strogatz, \emph{Nonlinear Dynamics and Chaos}, 2nd ed., Westview Press, Boulder, CO, 2015.
\bibitem{strogatz1988} S.~H. Strogatz, Love affairs and differential equations, \emph{Math. Mag.} 61 (1988) 35.
\bibitem{rinaldibook} S.~Rinaldi, F.~Della Rossa, F.~Dercole, A.~Gragnani, P.~Landi, \emph{Modeling Love Dynamics}, World Scientific, Singapore, 2016.
\bibitem{rinaldi1998} S.~Rinaldi, Laura and Petrarch: an intriguing case of cyclical love dynamics, \emph{SIAM J. Appl. Math.} 58 (1998) 1205--1221.
\bibitem{qixi} W.~L. Idema, Old tales for new times: some comments on the cultural translation of China's four great folktales in the twentieth century, \emph{Taiwan J. East Asian Stud.} 9(1) (2012).
\bibitem{guptasingh1982} U.~Gupta, P.~Singh, Exploratory study of love and liking and type of marriages, \emph{Indian J. Appl. Psychol.} 19(2) (1982) 92--97.
\bibitem{lakshmikantham1989} V.~Lakshmikantham, D.~D. Bainov, P.~S. Simeonov, \emph{Theory of Impulsive Differential Equations}, World Scientific, Singapore, 1989.
\bibitem{ambrosekakutani1942} W.~Ambrose, S.~Kakutani, Structure and continuity of measurable flows, \emph{Duke Math. J.} 9 (1942) 25--42.
\bibitem{demelovanstrien1993} W.~de Melo, S.~van Strien, \emph{One-Dimensional Dynamics}, Springer, Berlin, 1993.
\bibitem{ahmad2007} W.~M. Ahmad, R.~El-Khazali, Fractional-order dynamical models of love, \emph{Chaos Solitons Fractals} 33 (2007) 1367--1375.
\bibitem{parrypollicott1990} W.~Parry, M.~Pollicott, Zeta functions and the periodic orbit structure of hyperbolic dynamics, \emph{Ast\'erisque} 187--188 (1990).
\bibitem{shakespeare} W.~Shakespeare, \emph{Romeo and Juliet} (c.~1595).
\bibitem{guo2025} X.~Guo, C.~Huang, Z.~Han, R.~Wang, Q.~Wang, The effect of communication delay and environmental uncertainties on the evolution of love model, \emph{Chaos Solitons Fractals} 199 (2025) 116732.
\bibitem{liu2026} X.~Liu, Stochastic modeling of intimacy-conflict dynamics in non-traditional stable marriages, \emph{Electron. Res. Arch.} 34 (2026) 376--410.
\bibitem{liaoran2007} X.~Liao, J.~Ran, Hopf bifurcation in love dynamical models with nonlinear couples and time delays, \emph{Chaos Solitons Fractals} 31 (2007) 853--865.
\end{thebibliography}
\end{document}